\documentclass[11pt,twoside,a4paper]{article}
\usepackage{color,amscd,amsmath,amssymb,amsthm,latexsym,stmaryrd,authblk,mathabx,shuffle,mathrsfs,hyperref,tikz,tkz-tab} 
\usepackage[latin1]{inputenc}
\usepackage[T1]{fontenc}   
\usepackage[english]{babel}
\providecommand{\keywords}[1]{\textbf{\textit{Keywords.}} #1}
\providecommand{\AMSclass}[1]{\textbf{\textit{AMS classification.}} #1}
\input{xy}
\xyoption{all}
\theoremstyle{plain}
\newtheorem{theo}{Theorem}[section]
\newtheorem{lemma}[theo]{Lemma}
\newtheorem{cor}[theo]{Corollary}
\newtheorem{prop}[theo]{Proposition}
\newtheorem{defi}[theo]{Definition}

\theoremstyle{remark}
\newtheorem{remark}{Remark}[section]
\newtheorem{notation}{Notations}[section]
\newtheorem{example}{Example}[section]

\newcommand{\tun}{\begin{tikzpicture}[line cap=round,line join=round,>=triangle 45,x=0.5cm,y=0.5cm]
\clip(-0.2,-0.1) rectangle (0.2,0.2);
\begin{scriptsize}
\draw [fill=black] (0.,0.) circle (1pt);
\end{scriptsize}
\end{tikzpicture}}

\newcommand{\tdeux}{\begin{tikzpicture}[line cap=round,line join=round,>=triangle 45,x=0.5cm,y=0.5cm]
\clip(-.2,-.1) rectangle (0.2,0.7);
\draw [line width=.5pt] (0.,0.5)-- (0.,0.);
\begin{scriptsize}
\draw [fill=black] (0.,0.) circle (1pt);
\draw [fill=black] (0.,0.5) circle (1pt);
\end{scriptsize}
\end{tikzpicture}}

\newcommand{\ttroisun}{\begin{tikzpicture}[line cap=round,line join=round,>=triangle 45,x=0.5cm,y=0.5cm]
\clip(-0.5,-0.1) rectangle (0.5,0.7);
\draw [line width=0.5pt] (0.,0.)-- (-0.3,0.5);
\draw [line width=0.5pt] (0.,0.)-- (0.3,0.5);
\begin{scriptsize}
\draw [fill=black] (-0.3,0.5) circle (1pt);
\draw [fill=black] (0.,0.) circle (1pt);
\draw [fill=black] (0.3,0.5) circle (1pt);
\end{scriptsize}
\end{tikzpicture}}

\newcommand{\grun}{\begin{tikzpicture}[line cap=round,line join=round,>=triangle 45,x=0.5cm,y=0.5cm]
\clip(-0.2,-0.1) rectangle (0.2,0.2);
\begin{scriptsize}
\draw [fill=black] (0.,0.) circle (1pt);
\end{scriptsize}
\end{tikzpicture}}

\newcommand{\grtroisun}{\begin{tikzpicture}[line cap=round,line join=round,>=triangle 45,x=0.5cm,y=0.5cm]
\clip(-0.5,-0.1) rectangle (0.5,0.7);
\draw [line width=0.5pt] (0.,0.)-- (-0.3,0.5);
\draw [line width=0.5pt] (0.,0.)-- (0.3,0.5);
\draw [line width=0.5pt] (-0.3,0.5)-- (0.3,0.5);
\begin{scriptsize}
\draw [fill=black] (-0.3,0.5) circle (1pt);
\draw [fill=black] (0.,0.) circle (1pt);
\draw [fill=black] (0.3,0.5) circle (1pt);
\end{scriptsize}
\end{tikzpicture}}

\newcommand{\calB}{\mathcal{B}}
\newcommand{\calC}{\mathcal{C}}

\newcommand{\calE}{\mathcal{E}}

\newcommand{\calG}{\mathcal{G}}
\newcommand{\calH}{\mathcal{H}}

\newcommand{\calM}{\mathcal{M}}

\newcommand{\K}{\mathbb{K}}

\newcommand{\N}{\mathbb{N}}

\newcommand{\U}{\mathbb{U}}

\newcommand{\sym}{\mathfrak{S}}

\newcommand{\cl}{\mathrm{cl}}
\newcommand{\cc}{\mathrm{cc}}
\newcommand{\id}{\mathrm{Id}}

\newcommand{\QSym}{\mathbf{QSym}}
\newcommand{\NSym}{\mathbf{NSym}}

\newcommand{\Sym}{\mathbf{Sym}}

\newcommand{\Char}{\mathrm{Char}}

\newcommand{\alg}{\mathrm{Alg}}
\newcommand{\coalg}{\mathrm{Coalg}}
\newcommand{\bialg}{\mathrm{Bialg}}

\newcommand{\im}{\mathrm{Im}}
\newcommand{\vect}{\mathrm{Vect}}
\renewcommand{\ker}{\mathrm{Ker}}

\newcommand{\Endo}{\mathrm{End}}

\newcommand{\gr}{\mathrm{gr}}
\newcommand{\wt}{\mathrm{wt}}
\newcommand{\elim}{\mathrm{elim}_0}

\newcommand{\ZNSym}{\mathbf{Z}\NSym}

\renewcommand{\circledast}{{\odot\hspace{-1.9mm}\star\hspace{.3mm}}}
\newcommand{\uuline}[1]{\underline{\underline{#1}}}
\newcommand{\cocom}{{\mathrm{cocom}}}
\newcommand{\ZSym}{\mathbf{ZSym}}
\newcommand{\ord}{\mathrm{ord}}

\begin{document}

\title{Two graded terminal bialgebras}
\date{}
\author{Lo\"ic Foissy}
\affil{\small{Univ. Littoral Côte d'Opale, UR 2597
LMPA, Laboratoire de Mathématiques Pures et Appliquées Joseph Liouville
F-62100 Calais, France}.\\ Email: \texttt{foissy@univ-littoral.fr}}

\maketitle

\begin{abstract}
We introduce a graded bialgebra with a terminal property similar to the one of the Hopf algebra of quasi-symmetric functions, but in the category of non connected graded bialgebras. 
This bialgebra is defined as a sub-object of the graded dual and of the Sweedler dual of a noncommutative bialgebra generalizing the Hopf algebra of noncommutative symmetric functions.
We also define a sub-object which can be given a second coproduct, cointeracting with the first one, and show that it is the terminal object of the category of graded double bialgebras. 
As an application, a example based on graphs, with a coproduct defined by contraction and deletion of edges, is studied. This leads to the notion of Bergman coloration of edges, used in the theory of matroids.
\end{abstract}

\keywords{Sweedler dual; double bialgebra; terminal object; quasi-symmetric functions; Bergman fan; roots of unity}.\\

\AMSclass{16T10 16T05 16T30 16Y30 05C15}

\tableofcontents

\section*{Introduction}

Aguiar, Bergeron and Sottile introduced in \cite{Aguiar2006-2} a category of combinatorial Hopf algebras, briefly CHAs.
In their setting, a CHA is a pair $(H,\lambda)$, where $H=(H,m,\Delta)$ is a graded and connected bialgebra, and $\lambda$ is a character of $H$, that is to say an algebra morphism form $H$ to the base field $\K$.
They proved that this category has a terminal object, namely the Hopf algebra of quasi-symmetric functions $\QSym$, which we shall describe later.
This allows to define numerous combinatorial invariants, such as the chromatic (quasi)-symmetric function associated to a graph.
This is easily generalized to the category of pairs $(H,\lambda)$, where $H$ is a bialgebra, connected as a coalgebra but not necessarily graded, and $\lambda$ is a character of $H$. 
In this category, the terminal object is the Hopf algebra $\K[X]$, with its usual product and the coproduct defined by
\[\Delta(X)=X\otimes 1+1\otimes X,\]
and the character $\epsilon$ defined by $\epsilon(P)=P(1)$ for any $P\in \k[X]$.
We generalized in \cite{Foissy58} this terminal property with the deletion of the connectedness hypothesis:
then, $\QSym$ or $\K[X]$ is replaced by a bialgebra denoted by $\K[X]^\star$, defined as the Sweedler's dual of the bialgebra $\K[X]$, with the coproduct defined by $\delta(X)=X\otimes X$. This led us to the notion of spectrum of a bialgebra.

In the present work, we now consider the case where the bialgebras are graded, not necessarily connected. Let us be more precise:
we consider bialgebras $B$ admitting a decomposition into a direct sum of subspaces
\[B=\bigoplus_{n=0}^\infty B_n,\]
such that:
\begin{itemize}
\item For any $k$, $l\in \N$, $m(B_k\otimes B_l)\subseteq B_{k+l}$.
\item For any $n\in \N$, $\Delta(B_n)\subseteq \displaystyle \sum_{k=0}^n B_k\otimes B_{n-k}$.
\end{itemize}
We do not assume the connectedness condition (that is, $B_0$ is one-dimensional) anymore, nor that any $B_n$ is finite-dimensional.
We naturally restrict the morphisms to homogeneous ones, that is to say bialgebra morphisms $\phi:B\longrightarrow B'$ such that for any $n\in \N$, $\phi(B_n)\subseteq B'_n$. 
We shown that this category has a terminal object. Before describing it, let us recall a possible construction of $\QSym$, which will be an inspiration for this work.
The bialgebra $\NSym$ is a noncommutative version of the algebra of symmetric functions. It is the free associative algebra generated by elements $\sigma_n$, with $n\geq 1$, with the coproduct defined by
\begin{align*}
&\forall n\geq 1,&\Delta(\sigma_n)&=1\otimes \sigma_n+\sum_{i=1}^{n-1}\sigma_i\otimes \sigma_{n-i}+\sigma_n\otimes 1.
\end{align*}
It is graded and connected, with $\sigma_n\in \NSym_n$ for any $n\geq 1$. 
The homogeneous components $\NSym_n$ of $\NSym$ are finite-dimensional, with a basis given by the words $\sigma_{n_1}\cdots \sigma_{n_k}$, and $k\geq 0$, $n_1,\ldots,n_k\geq 1$, with $n_1+\cdots+n_k=n$. 
Moreover, for any $n\geq 1$, $\dim(\NSym_n)=2^{n-1}$. 
The graded dual $\displaystyle\QSym=\NSym^{*\gr}=\bigoplus_{n=0}^\infty \NSym_n^*$ of $\NSym$ is a bialgebra. A basis of $\QSym$ is given by duality with the basis of words $\sigma_{n_1}\cdots \sigma_{n_k}$, and is denoted by $((n_1,\ldots,n_k))_{k\in \N,\: n_1,\ldots,n_k\geq 1}$. 
The product of $\QSym$ is the quasi-shuffle product $\squplus$, which we won't detail here. For example, if $a,b,c\geq 1$,
\begin{align*}
(a)\squplus (b)&=(a,b)+(b,a)+(a+b),\\
(a,b)\squplus (c)&=(a,b,c)+(a,c,b)+(c,a,b)+(a,b+c)+(a+c,b).
\end{align*}
Its coproduct is the deconcatenation: for any $k\in \N$, any $n_1,\ldots,n_k\geq 1$,
\[\Delta((n_1,\ldots,n_k))=\sum_{i=0}^k (n_1,\ldots,n_i)\otimes (n_{i+1},\ldots,n_k).\]
A character of $\QSym$ is given by
\[\epsilon((n_1,\ldots,n_k))=\begin{cases}
1\mbox{ if }k\leq 1,\\
0\mbox{ otherwise}.
\end{cases}\]
Aguiar and Sottile proved that for any graded and connected bialgebra $B$ and any character $\lambda$ of $B$, there exists a unique homogeneous bialgebra morphism $\Phi_\lambda:B\longrightarrow \QSym$ such that $\epsilon\circ \Phi_\lambda=\lambda$. For any $b\in B$,
\[\Phi_\lambda(b)=\sum_{k=0}^\infty \sum_{n_1,\ldots,n_k\geq 1}\lambda^{\otimes k}\circ (\pi_{n_1}\otimes \cdots \otimes \pi_{n_k})\circ \Delta^{(k-1)}(b) (n_1,\ldots,n_k),\]
where $\pi_i:B\longrightarrow B_i$ is the canonical surjection for any $i\geq 1$, and $\Delta^{(k-1)}:B\longrightarrow B^{\otimes k}$ is the $(k-1)$-th iteration of $\Delta$.

We here generalize this construction as follows.The algebra $\ZNSym$ is freely generated by elements $\sigma_n$, $n\geq 0$. It is a bialgebra, with the coproduct defined by
\begin{align*}
&\forall n\geq 0,&\Delta(\sigma_n)&=\sum_{i=0}^n\sigma_i\otimes \sigma_{n-i}.
\end{align*}
The bialgebra $\NSym$ is isomorphic to the quotient of $\ZNSym$ by the ideal (which turns out to be a biideal) generated by $\sigma_0-1$. 
The bialgebra $\ZNSym$ is graded, with $\sigma_n$ homogeneous of degree $n$ for any $n\geq 0$. However, none of its homogeneous component is finite-dimensional, and $\ZNSym$ is not connected as a coalgebra. Unfortunately, its whole graded dual is not a bialgebra. 
We have to restrict ourselves to a sub-object $\ZNSym^{\star\gr}$, included in intersection of the graded dual $\ZNSym^{*\gr}$ and of the Sweedler dual $\ZNSym^\star$. 
Let us describe this sub-object. As an algebra, it is included in the whole dual of $\ZNSym$, which we identify with the space $\K^\Omega$ of sequences $(\lambda_\omega)_{\omega \in \Omega}$, where $\Omega$ is the set of finite sequences of natural integers:
\[\Omega=\bigsqcup_{n\geq 0}\N^n.\]
It is equipped with the product given by
\begin{align*}
&\forall \lambda,\mu \in \K^{\Omega},\:\forall (k_1,\ldots,k_n)\in\N^n,&(\lambda\mu)_{(k_1,\ldots,k_n)}&=\sum_{i_1=0}^{k_1}\cdots \sum_{i_n=0}^{k_n} \lambda_{i_1,\ldots,i_n}\mu_{k_1-i_1,\ldots,k_n-i_n}.
\end{align*}
Its $0$-th component $\ZNSym^{\star\gr}$ is the Sweedler dual of $\ZNSym_0$, which is isomorphic to $\K[X]$, and consequently $\ZNSym^{\star\gr}_0$ is generated by the following elements:
\begin{itemize}
\item For $\alpha\in \K\setminus\{0\}$, the element $\uuline{\alpha}$ defined by
\begin{align*}
&\forall (k_1,\ldots,k_n)\in \N^n,&\uuline{\alpha}_{(k_1,\ldots,k_n)}&=\begin{cases}
\alpha^n\mbox{ if }k_1=\cdots=k_n=0,\\
0\mbox{ otherwise}.
\end{cases}
\end{align*}
\item The element $\uuline{X}$ defined by 
\begin{align*}
&\forall (k_1,\ldots,k_n)\in \N^n,&\uuline{X}_{(k_1,\ldots,k_n)}&=\begin{cases}
n\mbox{ if }k_1=\cdots=k_n=0,\\
0\mbox{ otherwise}.
\end{cases}
\end{align*}
\item For $m\in \N$, the element $\uuline{\partial}^{(m)}$ defined by
\begin{align*}
&\forall (k_1,\ldots,k_n)\in \N^n,&\uuline{\partial}^{(m)}_{(k_1,\ldots,k_n)}&=\begin{cases}
1\mbox{ if }m=n \mbox{ and }k_1=\cdots=k_n=0,\\
0\mbox{ otherwise}.
\end{cases}
\end{align*}
\end{itemize}
These objects are used to described the whole $\ZNSym^{\star\gr}$, see Theorem \ref{theodescriptionZNSym}. 
Roughly speaking, the value of an element $\lambda$ on a word $\omega$ depends on the word obtained by eliminating the zeros in $\omega$, and then compute a combination of the preceding elements on the different words only formed of $0$ that have been deleted in the process. 
A particular character $\epsilon$ is defined on $\ZNSym^{\star\gr}$ in Proposition \ref{propcharacter}, and we prove that for any graded bialgebra $B$ and any character $\lambda$ of $B$, there exists a unique homogeneous bialgebra morphism $\Phi_\lambda$ from $B$ to $\ZNSym^{\star\gr}$, 
such that $\epsilon\circ \Phi_\lambda=\lambda$ (Theorem \ref{theoterminalNSym}).
Consequently, considering the character $\epsilon$ of $\QSym$, we obtain a homogeneous bialgebra morphism $\Phi_\epsilon$ from $\QSym$ to $\ZNSym^{\star\gr}$, which turns out to be injective, 
and hence defines a subbialgebra $\QSym'$ of $\ZNSym^{\star\gr}$ isomorphic to $\QSym$ (Proposition \ref{prop3.15}).
We give a necessary and sufficient condition on $\lambda$ to obtain that $\Phi_\lambda$ takes its values in $\QSym'$ (Proposition \ref{propQSym}).
This condition is always satisfied if $B$ is connected, and we get back in this way Aguiar and Sottile's theorem.
As an example, we construct a bialgebra morphism from a bialgebra of graphs $\calB_\calG$, whose coproduct is based on an extraction-contraction process on edges, to $\ZNSym^{\star\gr}$. 
It is based on Bergman colorations of edges (Definition \ref{defibergman}), a notion coming from the theory of matroids \cite{Feitchner2005}.

We then turn to graded double bialgebras, that is to say graded bialgebras $(B,m,\Delta)$, owning a second coproduct $\delta$, compatible with the first one $\Delta$, meaning that
\[(\Delta \otimes \id)\circ \delta=m_{1,3,24}\circ (\delta\otimes\delta)\circ \Delta,\]
where $m_{1,3,24}$ is defined by
\[m_{1,3,24}:\left\{\begin{array}{rcl}
B^{\otimes 4}&\longrightarrow&B^{\otimes 3}\\
b_1\otimes b_2\otimes b_3\otimes b_4&\longmapsto&b_1\otimes b_2\otimes b_3b_4.
\end{array}\right.\]
The simplest example is $(\K[X],m,\Delta,\delta)$, where $m$ is the usual product of $\K[X]$ and
\begin{align*}
\Delta(X)&=X\otimes 1+1\otimes X,&\delta(X)&=X\otimes X.
\end{align*}
See \cite{Calaque2011,Foissy38,Foissy37,Foissy40,Manchon2012,Manchon2018} for more examples and applications of double bialgebras.
The Hopf algebra $\QSym$ can be made a double bialgebra, with a second coproduct $\delta$ not so well-known as the first one $\Delta$, and that we will not detail here. For example, if $a,b\geq 1$,
\begin{align*}
\delta((a))&=(a)\otimes (a),\\
\delta((a,b))&=(a,b)\otimes ((a,b)+(b,a)+(a+b))+(a+b)\otimes (a,b).
\end{align*}
The counit of $\delta$ is precisely the character $\epsilon$ used for the terminal property of $\ZNSym^{\star\gr}$.
We plan to give $\ZNSym^{\star\gr}$ a second coproduct to make it a double bialgebra. It turns out that this is not possible, and we have to restrict ourselves to a smaller subbialgebra.
We  give $\ZNSym$ a second product $\diamond$ (Proposition \ref{prop4.1}), which can be described in terms of matrices (Proposition \ref{prop3.19}), similarly to Solomon's Mackey formula \cite{Solomon1976,Willigenburg1998}.
We define $\ZNSym^{\circledast}$ as the greatest subcoalgebra (for both coproducts) included in the intersection of $\ZNSym^{\star\gr}$ and of the Sweedler dual of the bialgebra $(\ZNSym,\diamond,\Delta)$, see Definition \ref{defi4.4} and Proposition \ref{propdualdouble}. 
We describe it in Theorem \ref{theo4.5}: shortly speaking, the $\uuline{\alpha}$ involved in $\ZNSym^{\circledast}$ have to be restricted to $\alpha$ being a root of the unity.
We finally show that $\ZNSym^{\circledast}$ is a double bialgebra, and a terminal object in the following sense: if $(B,m,\Delta,\delta)$ is a double bialgebra, such that $(B,m,\Delta)$ is graded, and
\begin{align*}
&\forall n\in \N,&\delta(B_n)&\subseteq B_n\otimes B,
\end{align*}
then there exists a unique double bialgebra morphism from $B$ to $\ZNSym^{\circledast}$, see Theorem \ref{theomorphismedouble}.
As a consequence, the subbialgebra $\QSym'$ of $\ZNSym^{\star\gr}$ is a double subbialgebra of $\ZNSym^{\circledast}$ (Corollary \ref{cor4.7}), isomorphic to $\QSym$.

This text is organized as follows. The first section is devoted to reminders on double bialgebras and on the Sweedler dual of a bialgebra. In particular, we give the description of the Sweedler dual of $\K[X]$, as in \cite{Foissy58}.
In the second section, we define the graded Sweedler dual of a graded bialgebra. We then introduce the bialgebra $\ZNSym$, describe its graded Sweedler dual (Theorem \ref{theodescriptionZNSym}) and shows its terminal property (Theorem \ref{theoterminalNSym}). We also give several corollaries, including links with $\QSym$.
The next section is devoted to double bialgebraic aspects. We firstly define a second product on $\ZNSym$, which we dualize on a subbialgebra $\ZNSym^\circledast$ in order to obtain a double bialgebra (Proposition \ref{propdualdouble}). We then prove the terminal property of $\ZNSym^\circledast$, in the category of graded double bialgebras (Theorem \ref{theomorphismedouble}).
The last section is devoted to an example based on graphs, leading as in \cite{Foissy58} to a combinatorial interpretation in terms of Bergman colorations of edges.

\section*{Notations}

\begin{enumerate}
\item $\K$ is a commutative, algebraically closed, field of characteristic zero. All the vector spaces in this text will be taken over $\K$. We put 
\[\U=\{\alpha\in \K\mid \exists n\geq 1, \:\alpha^n=1\}.\]
For any $N\geq 1$, we denote by $\U_N$ the subgroup of $N$-th roots of the unity in $\K\setminus \{0\}$:
\[\U_N=\{\alpha\in \K\mid \alpha^N=1\}.\]
As $\K$ is algebraically closed of characteristic zero, $\U_N$ is a cyclic group of order $N$.
\item We denote by $\N=\{0,1,2,3,\ldots\}$ the set of nonnegative integers, and by $\N_{>0}=\{1,2,3,\ldots\}$ the set of positive integers. 
\item \begin{enumerate}
\item Let $A$ and $A'$ be two algebras. We denote by $\alg(A,A')$ the set of algebra morphisms from $A$ to $A'$.
\item Let $C$ and $C'$ be two coalgebras. We denote by $\coalg(C,C')$ the set of coalgebra morphisms from $C$ to $C'$.
\item Let $B$ and $B'$ be two bialgebras. We denote by $\bialg(B,B')$ the set of bialgebra morphisms from $B$ to $B'$.
\end{enumerate}\end{enumerate}

\section{Reminders}

\subsection{Double bialgebras}

\begin{defi}
A double bialgebra is a family $(B,m,\Delta,\delta)$, such that:
\begin{enumerate}
\item $(B,m,\Delta)$ is a bialgebra. Its unit is denoted by $1_B$, and its counit by $\varepsilon_\Delta$.
\item $(B,m,\delta)$ is a bialgebra. Its counit is denoted by $\epsilon_\delta$.
\item We now see $B$ as a right comodule over the bialgebra $(B,m,\delta)$, with the coaction $\delta$. Then:
\begin{enumerate}
\item $\varepsilon_\Delta$ is a right comodule morphism, that is to say
\begin{align*}
&\forall b\in B,&(\varepsilon_\Delta\otimes \id)\circ \delta(b)&=\varepsilon_\Delta(b)1_B.
\end{align*}
\item $\Delta$ is a right comodule morphism, that is to say
\begin{align*}
(\Delta\otimes \id)\circ \delta&=m_{1,3,24}\circ(\delta\otimes\delta)\circ\Delta,
\end{align*}
where
\[m_{1,3,24}:\left\{\begin{array}{rcl}
B\otimes B\otimes B\otimes B&\longrightarrow&B\otimes B\otimes B\\
b_1\otimes b_2\otimes b_3\otimes b_4&\longmapsto&b_1\otimes b_3\otimes b_2b_4.
\end{array}\right.\]
\end{enumerate}\end{enumerate}\end{defi}

\begin{example}
The algebra $\K[X]$ is a double bialgebra, with the two multiplicative coproducts defined by
\begin{align*}
\Delta(X)&=X\otimes 1+1\otimes X,&\delta(X)&=X\otimes X. 
\end{align*}\end{example}

\begin{example}
\cite{Aguiar2006-2,Foissy31,Hazewinkel2005,Malvenuto1995}
The Hopf algebra $\QSym$ of quasi-symmetric functions is based on compositions, that is to say elements of the set $\Omega_{>0}=\displaystyle \bigsqcup_{n=0}^\infty \left(\N_{>0}\right)^n$. Note that $\Omega_{>0}$ is a monoid, for the concatenation product of finite sequences. 
The coproduct $\Delta$ of $\Sym$ is given by
\begin{align*}
&\forall \omega\in \Omega_{>0},&\Delta(\omega)&=\sum_{\omega=\omega'\omega''}\omega'\otimes \omega''.
\end{align*}
Its product is the quasi-shuffle product $\squplus$, which we do not detail here. For example, if $a$, $b$, $c$, $d\in \N_{>0}$,
\begin{align*}
(a)\squplus(b)&=(a,b)+(b,a)+(a+b),\\
(a)\squplus (b,c)&=(a,b,c)+(b,a,c)+(b,c,a)+(a+b,c)+(b,a+c),\\
(a,b)\squplus(c,d)&=(a,b,c,d)+(a,c,b,d)+(a,c,d,b)+(c,a,b,d)+(c,a,d,b)+(c,d,a,b)\\
&+(a+c,b,d)+(a+c,d,b)+(c,a+d,b)+(a,b+c,d)+(a,c,b+d)+(c,a,b+d)\\
&+(a+c,b+d).
\end{align*}
We define a character $\epsilon$ on $\QSym$ by
\begin{align*}
&\forall (\omega_1,\ldots,\omega_n)\in \Omega_{>0},&\epsilon((\omega_1,\ldots,\omega_n))&=\begin{cases}
1\mbox{ if }n\leq 1,\\
0\mbox{ otherwise}.
\end{cases}
\end{align*}
The second coproduct $\delta$ is more complicated and we won't detail it here. For example, if $a$, $b$, $c\in \N_{>0}$,
\begin{align*}
\delta((a))&=(a)\otimes (a),\\
\delta((a,b))&=(a,b)\otimes (a)\squplus(b)+(a+b)\otimes (a,b),\\
\delta((a,b,c))&=(a,b,c)\otimes (a)\squplus(b)\squplus(c)+(a+b,c)\otimes (a,b)\squplus(c)\\
&+(a,b+c)\otimes (a)\squplus (b,c)+(a+b+c)\otimes (a,b,c).
\end{align*}
Its counit is the character $\epsilon$ previously defined. The bialgebra $(\QSym,\squplus,\Delta)$ is graded, with
\begin{align*}
&\forall k\in \N,&\QSym_k&=\vect((\omega_1,\ldots,\omega_n)\in \Omega_{>0}\mid \omega_1+\cdots+\omega_n=k).
\end{align*}
Moreover, for any $n\in \N$, $\delta(\QSym_n)\subseteq \QSym_n\otimes \QSym_n$.
\end{example}

Other examples, widely based on combinatorial objects (graphs, hypergraphs, posets, partitions, etc), can be found in \cite{Calaque2011,Foissy38,Foissy34,Foissy36,Manchon2012,Manchon2018}.

\subsection{Sweedler dual of an algebra}

We now recall and prove elementary results on tensor products and duality, as these results will play a central role in the sequel. These results can be found in \cite[Part 2.12]{Cartier2021} and in \cite{Foissy58}, with the proofs we omit here.

\begin{lemma}
Let $V$ and $W$ be vector spaces. The following linear map is injective:
\[\theta_{V,W}:\left\{\begin{array}{rcl}
V^*\otimes W^*&\longrightarrow&(V\otimes W)^*\\
f\otimes g&\longmapsto&\left\{\begin{array}{rcl}
V\otimes W&\longrightarrow&\K\\
x\otimes y&\longmapsto&f(x)g(y).
\end{array}\right.
\end{array}\right.\]
It is bijective if, and only if, $V$ or $W$ is finite-dimensional. 
\end{lemma}

\begin{prop}
Let $(B,\Delta)$ be a coalgebra. We put $\Delta^\star=\Delta^*\circ \theta_{B,B}:B^*\otimes B^*\longrightarrow B^*$. Then $(B^*,\Delta^\star)$ is an algebra, whose unit is the counit $\varepsilon_\Delta$ of $B$. 
\end{prop}

\begin{prop}\label{propdualsweedler}\begin{enumerate}
\item Let $(B,m,1_B)$ be an algebra. There exists a maximal subspace $B^\star$ of $B^*$, such that $m^*(B^\star)\subseteq \theta_{B,B}(B^\star \otimes B^\star)$. 
Moreover, putting $m^\star=\theta_{B,B}^{-1}\circ m^*:B^\star\longrightarrow B^\star\otimes B^\star$, then $(B^\star,m^\star,\varepsilon_{m^\star})$ is a coalgebra, whose counit is given by
\[\varepsilon_{m^\star}:\left\{\begin{array}{rcl}
B^\star&\longrightarrow&\K\\
f&\longmapsto&f(1_B).
\end{array}\right.\]
This coalgebra $B^\star$ is called the Sweedler dual, or finite dual, or restricted dual, or Hopf dual, of $B$. For any $f\in B^*$, $f\in B^\star$ if, and only if, there exists a finite-codimensional ideal $I$ of $B$, such that $I\subseteq \ker(f)$.
\item Let $(B,m,\Delta,1_B,\varepsilon_\Delta)$ be a bialgebra. Then $B^\star$ is a subalgebra of $(B^*,\Delta^\star)$, and $(B^\star,\Delta^\star,m^\star)$ is a bialgebra.
\end{enumerate}\end{prop}

\begin{lemma}\label{lemmaadjoint}
Let $A$ be an algebra and $C$ be a coalgebra.
\begin{enumerate}
\item Let $\psi\in \alg(A,C^*)$. We consider the map
\[\psi^\star:\left\{\begin{array}{rcl}
C&\longrightarrow&A^\star\\
c&\longmapsto&\psi^\star(c):\left\{\begin{array}{rcl}
A&\longrightarrow&\K\\
a&\longmapsto&\psi^\star(c)(a)=\psi(a)(c).
\end{array}\right.
\end{array}\right.\]
Then $\psi^\star$ is well-defined and belongs to $\coalg(C,A^\star)$.
\item Let $\phi\in \coalg(C,A^\star)$. We consider the map
\[\phi^\star:\left\{\begin{array}{rcl}
A&\longrightarrow&C^*\\
a&\longmapsto&\phi^\star(a):\left\{\begin{array}{rcl}
C&\longrightarrow&\K\\
c&\longmapsto&\phi^\star(a)(c)=\phi(c)(a).
\end{array}\right.
\end{array}\right.\]
Then $\phi^\star\in \alg(A,C^*)$.
\item For any $\psi\in \alg(A,C^*)$, for any $\phi\in \coalg(C,A^\star)$, $\psi^{\star\star}=\psi$, and $\phi^{\star\star}=\phi$.
\end{enumerate}\end{lemma}

\begin{lemma}\label{lemmebigebre}
Let $B$ and $B'$ be two bialgebras. The following map is a bijection:
\[\left\{\begin{array}{rcl}
\bialg(B,B'^\star)&\longrightarrow&\bialg(B',B^\star)\\
\phi&\longmapsto&\phi^\star.
\end{array}\right.\]
\end{lemma}

\subsection{Sweedler dual of $\K[X]$}

Let us recall the construction of \cite{Foissy58}, a modification of the result proved in \cite{Montgomery93}, as the coproduct on $\K[X]$ is not the same.
Let $B=(\K[X],m,\delta)$ be the bialgebra where $m$ is the usual product of $\K[X]$ and, for any $n\geq 0$, $\delta(X^n)=X^n\otimes X^n$. We identify $\K[X]^*$ with $\K^\N$, through the map
\[\left\{\begin{array}{rcl}
\K[X]^*&\longrightarrow&\K^\N\\
f&\longmapsto&(f(X^n))_{n\geq 0}.
\end{array}\right.\]
The Sweedler dual of $B$ is denoted by $\K[X]^\star$. It is identified with a subalgebra of $\K^\N$, with the Cauchy product defined by
\begin{align*}
&\forall  \lambda=(\lambda_n)_{n\geq 0},\: \forall \mu=(\mu_n)_{n\geq 0} \in \K^\N,&\lambda\mu=(\lambda_n\mu_n)_{n\geq 0}.
\end{align*}
Let us consider the following elements of $\K[X]^\star$:
\begin{itemize}
\item For $\alpha\in \K\setminus \{0\}$, $\underline{\alpha}=(\alpha^n)_{n\geq 0}$.
\item $\underline{X}=(n)_{n\geq 0}$.
\item For $i\in \N$, $\partial^{(i)}=(\delta_{i,n})_{n\geq 0}$.
\end{itemize}
Then any element of $\K[X]^\star$ can be uniquely written as
\[\lambda=\sum_{i=0}^\infty a_i\partial^{(i)}+\sum_{\alpha \neq 0} \underline{\alpha} P_\alpha(\underline{X}),\]
where $(a_i)_{i\geq 0}\in \K^\N$ and $(P_\alpha)_{\alpha\in\K\setminus\{0\}}\in \K[X]^{\K\setminus\{0\}}$, both with finite supports.
For any $\alpha$, $\beta\in \K\setminus\{0\}$, for any $i,j\in \N$,
\begin{align*}
\underline{\alpha}\underline{\beta}&=\underline{\alpha\beta},&\partial^{(i)}\underline{\alpha}&=\alpha^i \partial^{(i)},&\partial^{(i)}\underline{X}&=i\partial^{(i)},&\partial^{(i)}\partial^{(j)}&=\delta_{i,j}\partial^{(i)}.
\end{align*}
The unit of $\K[X]^\star$ is $\underline{1}$.
The coproduct of $\K[X]^\star$ is given by
\begin{align*}
&\forall \alpha\in \K\setminus\{0\},&\Delta(\underline{\alpha})&=\underline{\alpha}\otimes \underline{\alpha},\\
&\forall n\in \N,&\Delta\left(\partial^{(n)}\right)&=\sum_{i=0}^n \partial^{(i)}\otimes \partial^{(n-i)},\\
&&\Delta(\underline{X})&=\underline{X}\otimes \underline{1}+\underline{1}\otimes \underline{X}.
\end{align*}
For $\alpha\in \K$, we put
\[\K[X]^\star_\alpha=\begin{cases}
\vect(\partial^{(n)}\mid n\geq 0)\mbox{ if }\alpha=0,\\
\{\underline{\alpha}P(\underline{X})\mid P\in \K[X]\}\mbox{ otherwise}.
\end{cases}\]
Then $\K[X]^\star_\alpha$ is a subcoalgebra of $\K[X]^\star$, and
\[\K[X]^\star=\bigoplus_{\alpha\in \K} \K[X]^\star_\alpha.\]
Moreover, for any $\alpha$, $\beta\in \K$, $\K[X]^\star_\alpha \K[X]^\star_\beta=\K[X]^\star_{\alpha\beta}$.

The following map is a character of $\K[X]^\star$:
\[\epsilon:\left\{\begin{array}{rcl}
\K[X]^\star&\longrightarrow&\K\\
\lambda&\longmapsto&\lambda_1.
\end{array}\right.\]
We proved the following terminal property in \cite[Theorem 3.18]{Foissy58}:

\begin{theo}\label{theoterminal}
Let $B$ be a bialgebra, and let  $\lambda\in \Char(B)$. For any $x\in B$, we put $\phi_\lambda(x)=(\lambda^{\star n}(x))_{n\geq 0}\in \K^\N$. Then $\phi_\lambda:B\longrightarrow \K[X]^\star$ is a bialgebra morphism.
Moreover, $\phi$ is the unique element of $\bialg(B,\K[X]^\star)$ such that $\epsilon\circ \phi_\lambda=\lambda$.
\end{theo}

The subalgebra of $\K[X]^\star$ generated by the elements $\underline{\alpha}$, with $\alpha\in \U$, $\underline{X}$, and $\partial^{(n)}$ for $n\in \N$, is denoted by $\K[X]^\circledast$.
It is a subbialgebra of $\K[X]^\star$, which is made double with the following coproduct $\delta$:
\begin{align*}
&\forall \alpha\in \U,&\delta(\underline{\alpha})&=\frac{1}{o(\alpha)}\sum_{i=0}^{o(\alpha)-1}\sum_{j=0}^{o(\alpha)-1} \alpha^{-ij} \underline{\alpha}^i\otimes \underline{\alpha}^j,\\
&\forall n\geq 1,&\delta\left(\partial^{(n)}\right)&=\sum_{k,l\geq 1,\:kl=n}\partial^{(k)}\otimes \partial^{(l)},\\
&&\delta\left(\partial^{(0)}\right)&=\partial^{(0)}\otimes \underline{1}+\underline{1}\otimes \partial^{(0)}-\partial^{(0)}\otimes \partial^{(0)},\\
&&\delta(\underline{X})&=\underline{X}\otimes \underline{X},
\end{align*}
where $o(\alpha)$ is the order of $\alpha$ in the group $\U$. Its counit is the restriction of the character $\epsilon$ defined earlier.
We proved in \cite[Theorem 4.5]{Foissy58} the following terminal property:

\begin{theo}
Let $(B,m,\Delta,\delta)$ be a double bialgebra. The counit  of the coproduct $\delta$ is denoted by $\epsilon_\delta$.Then $\phi_{\epsilon_\delta}$ is the unique morphism of double bialgebras from $B$ to $\K[X]^\circledast$. 
\end{theo}

\section{The graded situation}

\subsection{Graded dual and graded Sweedler dual}

\begin{defi}
Let $B$ be a bialgebra. A graduation of $B$ is a sequence $(B_n)_{n\geq 0}$ of subspaces of $B$ such that:
\begin{enumerate}
\item $\displaystyle B=\bigoplus_{n=0}^\infty B_n$.
\item For any $k,l\in \N$, $m(B_k\otimes B_l)\subseteq B_{k+l}$.
\item For any $n\in \N$, $\displaystyle \Delta(B_n)\subseteq \bigoplus_{k=0}^N B_k\otimes B_{n-k}$.
\end{enumerate}
We do not assume any condition of finite-dimensionality for the subspaces $B_n$.
A graded bialgebra is a pair $\left(B,(B_n)_{n\geq 0}\right)$, where $B$ is a bialgebra and $(B_n)_{n\geq 0}$ a graduation of $B$.
\end{defi}

\begin{lemma}
Let $\left(B,(B_n)_{n\geq 0}\right)$ be a graded bialgebra. Then $1_B\in B_0$ and for any  $n\geq 1$, $\varepsilon_\Delta(B_n)=\{0\}$.
\end{lemma}

\begin{proof}
Let us decompose $1_B$ into its components:
\[1_B=\sum_{k=0}^N 1_k.\]
Let $x\in B$, homogeneous of a certain degree $n$. Then
\[x=1_Bx=\sum_{k=0}^N \underbrace{1_kx}_{\in B_{n+k}}\in B_n,\]
so, $x=1_0x$, by comparison of the homogeneous components of degree $n$. By bilinearity of the product, for any $x\in B$, $1_0x=x$. In particular, for $x=1_B$, we obtain $1_B=1_0 1_B=1_0$. So $1_B\in B_0$.

Let $\varepsilon_0$ be defined by
\begin{align*}
&\forall n\in \N,\: \forall x\in B_n,&\varepsilon_0(x)&=\begin{cases}
\varepsilon(x)\mbox{ if }n=0,\\
0\mbox{ if }n\geq 1.
\end{cases}\end{align*}
Let $x\in B$, homogeneous of a certain degree $n$. denote by $x_k$ the component of $\Delta(x)$ in $B_{n-k}\otimes B_k$. We have
\[\Delta(x)=\sum_{k=0}^n x_k.\]
Then
\[x=(\varepsilon\otimes \id_B)\circ \Delta(x)=\sum_{k=0}^n  \underbrace{(\varepsilon\otimes \id)(x_k)}_{\in B_k}\in B_n.\]
Therefore, 
\[(\varepsilon\otimes \id)(x_k)=\begin{cases}
x\mbox{ if }k=n,\\
0\mbox{ otherwise}.
\end{cases}\]
Moreover, 
\begin{align*}
(\varepsilon_0\otimes \id)(x_k)&=\begin{cases}
(\varepsilon\otimes \id)(x_n)\mbox{ if }k=n,\\
0\mbox{ otherwise}
\end{cases}\\
&=\begin{cases}
x\mbox{ if }k=n,\\
0\mbox{ otherwise}.
\end{cases}
\end{align*}
Summing over $k$, we obtain that $(\varepsilon_0\otimes \id)\circ \Delta(x)=x$. Applying $\varepsilon$, we obtain
\[\varepsilon(x)=(\varepsilon_0\otimes \id)\circ \Delta(x)=\varepsilon_0\circ (\id\otimes \varepsilon)\circ \Delta(x)=\varepsilon_0(x),\]
so $\varepsilon=\varepsilon_0$. 
\end{proof}

\begin{remark}
As a consequence, $B_0$ is a subbialgebra of $B$.
\end{remark}

\begin{defi}
Let $B$ and $B'$  be two graded bialgebras. A morphism of graded bialgebras is a bialgebra morphism $\phi:B\longrightarrow B'$ such that for any $n\in \N$, $\phi(B_n)\subseteq B'_n$.
The set of morphisms of graded bialgebras from $B$ to $B'$ is denoted by $\bialg_\gr(B,B')$. 
\end{defi}

\begin{defi}
Let $B$ be a graded bialgebra. For any $n\in \N$, we identify $B_n^*$ with the subspace of $B^*$ given by
\[\left(\bigoplus_{m\neq n}B_m\right)^\perp=\{\lambda \in B^*\mid \forall m\neq n, \: \lambda(B_m)=\{0\}\}.\]
The graded dual of $B$ is
\[B^{\gr}=\bigoplus_{n=0}^\infty B_n^*\subseteq B^*.\]
It is a subalgebra of $B^*$, and is graded with the sequence $(B^*_n)_{n\geq 0}$. 
\end{defi}

\begin{remark}
Usually, $B^{\gr}$ is not included in $B^\star$. However, it is the case where for any  $n\in\N$, $B_n$ is finite-dimensional, and then $B^{\gr}$ is a subbialgebra of $B^\star$, which is graded with the sequence $(B^*_n)_{n\geq 0}$. 
Indeed, for any $n\geq 0$, $\displaystyle \bigoplus_{m>n}B_m$ is a finite-codimensional ideal of $B$. Therefore, as $f\in B_n^*$ vanishes on this ideal, it belongs to $B^\star$.
\end{remark}

\begin{prop}
Let $B$ be a graded bialgebra. We put $B^{\star\gr}=B^\star\cap B^{\gr}$. Then $B^{\star\gr}$ is a subbialgebra of $B^\star$, and is graded with the sequence $(B^{\star\gr}\cap B_n^*)_{n\in \N}$. It will be called the graded Sweedler dual of $B$.
\end{prop}

\begin{proof}
As both $B^\star$ and $B^{\gr}$ are subalgebras of $B^*$, their intersection $B^{\star\gr}$ is also a subalgebra of $B^*$.
For any $k\in \N$, we denote by $\pi_k:B^{\gr}\longrightarrow B_k^*$ the canonical projection. Let $\lambda\in B^{\star\gr}$. We put
\[\lambda=\lambda_0+\cdots+\lambda_n,\]
with $n\geq 0$ and $\lambda_i\in B_i^*$ for $i\in \{0,\ldots,n\}$. Let $C$ be the smallest subcoalgebra of $B^\star$ that contains $\lambda$. It is finite-dimensional \cite{Cartier2021}[Theorem 2.6.1]. We put
\[C'=\bigoplus_{n=0}^\infty \pi_n(C)\subseteq B^{\gr}.\]
Let $\mu\in \pi_n(C)$, with $n\in \N$. We put $\mu=\pi_n(\nu)$, with $\nu\in C$. We put $\displaystyle \Delta(\nu)=\sum_\nu \nu^{(1)}\otimes \nu^{(2)}$.
\begin{align*}
m^*(\mu)&=m^*\circ \pi_n(\nu)\\
&=\sum_{k=0}^n (\pi_k\otimes \pi_{n-k})\circ m^*(\nu)\\
&=\sum_{k=0}^n \sum_\nu \pi_k\left(\nu^{(1)}\right)\otimes \pi_k\left(\nu^{(2)}\right)\in \theta_{B,B}(C'\otimes C').
\end{align*}
Consequently, $C'\subseteq B^\star$. Therefore, for any $n\geq 0$, $\pi_n(\lambda) \in C'\subseteq B^{\star\gr}$, so
\[B^{\star\gr}=\bigoplus_{n=0}^\infty B^{\star\gr}\cap B_n^*,\]
and $B^{\star\gr}$ is a graded subalgebra of $B^{\gr}$. Let $n\geq 0$ and $\lambda \in  B^{\star\gr}\cap B_n^*$.
\begin{align*}
\Delta(\lambda)&=m^*(\lambda)=m^*\circ \pi_n(\lambda)=\sum_{k=0}^n \sum_\mu (\pi_k\otimes \pi_{n-k})\circ m^*(\lambda)\in \bigoplus_{k=0}^n B^{\star\gr}\cap B_k^*\otimes B^{\star\gr}\cap B_{n-k}^*,
\end{align*}
so $B^{\star\gr}$ is a graded bialgebra. 
\end{proof}

If $B$ is a graded bialgebra, then $B_0$ is a subbialgebra of $B$. 

\begin{lemma}\label{lemmeB0}
Let $B$ be a graded bialgebra. Then $B^{\star\gr}_0=B_0^\star$.
\end{lemma}

\begin{proof}
$\subseteq$. By homogeneity, $m^*( B^{\star\gr}_0)\subseteq \theta_{B,B}(B_0^{\star\gr}\otimes B_0^{\star\gr})=\theta_{B_0,B_0}(B_0^{\star\gr}\otimes B_0^{\star\gr})$, so $B^{\star\gr}_0\subseteq B_0^\star$.

$\supseteq$. By definition, $m^*(B_0^\star)\subseteq \theta_{B_0,B_0}(B_0^\star\otimes B_0^\star)=\theta_{B,B}(B_0^\star\otimes B_0^\star)$, so $B_0^\star \subseteq B^\star$. As a consequence, $B_0^\star\subseteq B^{\star\gr}$.
\end{proof}

\begin{remark}
We already observed that if for any $n\in \N$, $B_n$ is finite-dimensional, then $B^{*\gr}\subseteq B^\star$, so in this case, $B^{\star\gr}=B^\gr$. 
\end{remark}

\begin{lemma}\label{lemmehomogene}
Let $B$ and $B'$ be two graded bialgebras, and $\phi\in \bialg(B,B'^\star)$. Then $\phi\in \bialg_\gr(B,B'^{\star\gr})$ if, and only if, $\phi^\star\in \bialg_\gr(B',B^{\star\gr})$.
\end{lemma}

\begin{proof}
Let $\phi\in \bialg_\gr(B,B'^{\star\gr})$. For any $n\geq 0$, $\phi(B_n)\subseteq B'^*_n$. Therefore, $\phi^*(B'^*_n)\subseteq B_n^*$, and by biduality, $\phi^\star(B'_n)\subseteq B_n^*$. 
So $\phi$ takes its values in $B^{*\gr}\cap B^\star=B^{\star\gr}$, and is homogeneous, so belongs to $\bialg_\gr(B',B^{\star\gr})$. Permuting the role of $B$ and $B'$, if $\phi^\star \in \bialg_\gr(B',B^{\star\gr})$, then $\phi=\phi^{\star\star}\in \bialg_\gr(B,B'^{\star\gr})$. 
\end{proof}

\subsection{The bialgebra $\ZNSym$ and its graded Sweedler dual}

\begin{defi}
The bialgebra $\ZNSym$ is, as an algebra, the unitary, noncommutative free algebra $\K\langle \sigma_n\mid n\geq 0\rangle$. It is a bialgebra, with the multiplicative coproduct defined by
\begin{align*}
&\forall n\geq 0,&\Delta(\sigma_n)&=\sum_{k=0}^n \sigma_k\otimes \sigma_{n-k}.
\end{align*}
It is graded, with 
\begin{align*}
&\forall n\in \N,&\ZNSym_n&=\vect(\sigma_{i_1}\cdots \sigma_{i_k}\mid k\geq 0, i_1+\cdots+i_k=n).
\end{align*}
The counit $\varepsilon_\Delta$ of $(\ZNSym,\Delta)$ is the algebra morphism from $\ZNSym$ to $\K$ such that
\begin{align*}
&\forall n\in \N,&\varepsilon_\Delta(\sigma_n)&=\delta_{n,0}.
\end{align*}\end{defi}

\begin{notation}\begin{enumerate}
\item We denote by $\Omega$ the set of finite sequences of elements of $\N$, including the empty sequence $\emptyset$:
\[\Omega=\bigsqcup_{n\in \N}\N^n.\]
\item For any $(i_1,\ldots,i_n)\in \Omega$, we put $\sigma_{i_1,\ldots,i_n}=\sigma_{i_1}\cdots \sigma_{i_n}\in \ZNSym$. 
Then $(\sigma_\omega)_{\omega \in \Omega}$ is a basis of $\ZNSym$. For any $\omega,\omega'\in \Omega$, $\sigma_\omega\sigma_{\omega'}=\sigma_{\omega\omega'}$. The unit is $\sigma_\emptyset$.
\item For any $\omega=(i_1,\ldots,i_n)\in \Omega$, we put
\begin{align*}
\ell(\omega)&=n,&\wt(\omega)&=i_1+\cdots+i_n.
\end{align*}\end{enumerate}\end{notation}

We now identify the dual $\ZNSym^*$ of $\ZNSym$ with $\K^\Omega$, through the map
\[\left\{\begin{array}{rcl}
\K^\Omega&\longrightarrow&\ZNSym^*\\
(\lambda_\omega)_{\omega\in \Omega}&\longmapsto&\left\{\begin{array}{rcl}
\ZNSym&\longrightarrow&\K\\
\sigma_\omega&\longmapsto&\lambda_\omega.
\end{array}\right.\end{array}\right.\]
Dualizing the coproduct of $\ZNSym$, we obtain the product of $\ZNSym^*$. If $\lambda$, $\mu\in \K^\Omega$, for any $(k_1,\ldots,k_n)\in \Omega$,
\[\lambda\mu_{(k_1,\cdots,k_n)}=\sum_{\substack{i_1+j_1=k_1,\\ \vdots \\ i_n+j_n=k_n}} \lambda_{(i_1,\ldots,i_n)}\mu_{(j_1,\ldots,j_n)},\]
which we shortly write as
\[\lambda\mu_\omega=\sum_{\omega=\omega'+\omega''} \lambda_{\omega'}\mu_{\omega''}.\]
The unit is $1_{\ZNSym^*}=\varepsilon_\Delta$: 
\begin{align*}
&\forall\omega\in \Omega,&\left(1_{\ZNSym^*}\right)_\omega&=\delta_{\wt(\omega),0}.\end{align*}
The counit of $\ZNSym$ is given by
\begin{align*}
&\forall \lambda\in \ZNSym^{\star\gr},&\varepsilon_\Delta(\lambda)&=\lambda_\emptyset.
\end{align*}

The bialgebra $\ZNSym_0$ is $\K[\sigma_0]$, with the multiplicative coproduct given by $\Delta(\sigma_0)=\sigma_0\otimes \sigma_0$, so $\ZNSym_0$ is isomorphic to $(\K[X],m,\Delta)$. By Lemma \ref{lemmeB0}, $\ZNSym^{\star\gr}_0$ is isomorphic to $\K[X]^\star$. We obtain more precisely:

\begin{prop}\label{prop4.6}
The bialgebra $\ZNSym^{\star\gr}_0$ is isomorphic to $\K[X]^\star$, through the isomorphism of bialgebras
\[\Xi:\left\{\begin{array}{rcl}
\K[X]^\star&\longrightarrow&\ZNSym^{\star\gr}_0\\
(\lambda_n)_{n\geq 0}&\longmapsto&(\lambda_\omega)_{\omega\in \Omega}\mbox{ with }\lambda_\omega=\begin{cases}
\lambda_{\ell(\omega)}\mbox{ if }\wt(\omega)=0,\\
0\mbox{ otherwise}.
\end{cases}
\end{array}\right.\]
\end{prop}

Consequently, we define the following elements in $\ZNSym^{\star\gr}_0$:
\begin{itemize}
\item For $\alpha\in \K\setminus\{0\}$, $\uuline{\alpha}=\Xi(\underline{\alpha})$. With more details,
\begin{align*}
&\forall \omega\in \Omega,&\uuline{\alpha}_\omega
&=\begin{cases}
\alpha^{\ell(\omega)}\mbox{ if }\wt(\omega)=0,\\
0\mbox{ otherwise}.
\end{cases}\end{align*}
In particular, $1_{\ZNSym^*}=\uuline{1}$. Moreover,
\begin{align*}
\Delta(\uuline{\alpha})&=\uuline{\alpha}\otimes \uuline{\alpha},&\varepsilon_\Delta(\uuline{\alpha})&=1.
\end{align*}
\item $\uuline{X}=\Xi(\underline{X})$. With more details,
\begin{align*}
&\forall \omega\in \Omega,&\uuline{X}_\omega&=\begin{cases}
\ell(\omega)\mbox{ if }\wt(\omega)=0,\\
0\mbox{ otherwise}.
\end{cases}\end{align*}
Moreover, 
\begin{align*}
\Delta(\uuline{X})&=\uuline{X}\otimes \uuline{1}+\uuline{1}\otimes \uuline{X},&\varepsilon_\Delta(\uuline{X})&=0.
\end{align*}
\item For $n\in \N$, $\uuline{\partial}^{(n)}=\Xi\left(\partial^{(n)}\right)$. With more details,
\begin{align*}
&\forall \omega\in \Omega,&\uuline{\partial}^{(n)}_\omega&=\begin{cases}
\delta_{\ell(\omega),n}\mbox{ if }\wt(\omega)=0,\\
0\mbox{ otherwise}.
\end{cases}\end{align*}
Moreover,
\begin{align*}
\Delta\left(\uuline{\partial}^{(n)}\right)&=\sum_{i=0}^n \uuline{\partial}^{(i)}\otimes \uuline{\partial}^{(n-i)},&\varepsilon_\Delta\left(\uuline{\partial}^{(n)}\right)&=\delta_{n,0}.
\end{align*}\end{itemize}

\begin{lemma}
Let $\alpha\in \K\setminus \{0\}$, and $\lambda\in \ZNSym^*$. 
\begin{align*}
&\forall \omega\in \Omega,&(\uuline{\alpha}\lambda)_\omega&=\alpha^{\ell(\omega)}\lambda_\omega.
\end{align*}\end{lemma}

\begin{proof}
Indeed,
\begin{align*}
(\uuline{\alpha}\lambda)_\omega&=\sum_{\omega=\omega'+\omega''}\uuline{\alpha}_{\omega'}\lambda_{\omega''}
=\uuline{\alpha}_{(0,\ldots,0)}\lambda_\omega+0=\alpha^{\ell(\omega)}\lambda_\omega. \qedhere
\end{align*}\end{proof}

\begin{lemma}
\label{lemmecharacteresgradues}
Let $B$ be a graded bialgebra. The following map is a bijection:
\[\iota:\left\{\begin{array}{rcl}
\bialg_\gr(\ZNSym,B^{\star\gr})&\longrightarrow&\Char(B)\\
\phi&\longmapsto&\left\{\begin{array}{rcl}
B&\longrightarrow&\K\\
x&\longmapsto&\displaystyle \sum_{n=0}^\infty \phi(\sigma_n)(x).
\end{array}\right.
\end{array}
\right.\]
\end{lemma}

\begin{proof}
Let $\phi\in \bialg_\gr(\ZNSym,B^{\star\gr})$. As $\phi$ is homogeneous, for any $n\in \N$, $\phi(\sigma_n)\in B_n^*$. Therefore, for any $x\in B$, the sequence $(\phi(\sigma_n)(x))_{n\in \N}$ is finitely supported, and the sum $\iota(\phi)(x)=\displaystyle \sum_{n=0}^\infty \phi(\sigma_n)(x)$ is well-defined. 
Let us show that $\iota(\phi)$ is a character of $B$. Firstly, as $1_B$ is homogeneous of degree $0$,
\[\iota(\phi)(1_B)=\phi(\sigma_0)(1_B)+0=\varepsilon_\Delta\circ \phi(\sigma_0)=\varepsilon_\Delta(\sigma_0)=1.\]
Let $x,y\in B$.
\begin{align*}
\iota(\phi)(xy)&=\sum_{n=0}^\infty \phi(\sigma_n)(xy)\\
&=\sum_{n=0}^\infty \Delta\circ \phi(\sigma_n)(x\otimes y)\\
&=\sum_{n=0}^\infty(\phi\otimes\phi)\circ \Delta(\sigma_n)(x\otimes y)\\
&=\sum_{n=0}^\infty\sum_{k=0}^n (\phi\otimes\phi)(\sigma_k\otimes \sigma_{n-k})(x\otimes y)\\
&=\sum_{k=0}^\infty \sum_{l=0}^\infty \phi(\sigma_k)(x)\phi(\sigma_l)(y)\\
&=\iota(\phi)(x)\iota(\phi)(y),
\end{align*}
so $\iota(\phi) \in \Char(B)$. We obtain that this map $\iota$ is well-defined.

Let $\phi$, $\psi\in \bialg_\gr(\ZNSym,B^{\star\gr})$, such that $\iota(\phi)=\iota(\psi)$: this character of $B$ is denoted by $\lambda$. Let $m,n\in \N$. For any $x\in B_n$, as $\phi(\sigma_m)\in B_m^*$,
\begin{align*}
\phi(\sigma_m)(x)&=\begin{cases}
\lambda(x)\mbox{ if }m=n,\\
0\mbox{ otherwise}
\end{cases}\\
&=\psi(\sigma_m)(x).
\end{align*}
So for any $m\in \N$, $\phi(\sigma_m)=\psi(\sigma_m)$. As both $\phi$ and $\psi$ are algebra morphisms, $\phi=\psi$, so $\iota$ is injective.

Let $\lambda\in \Char(B)$. For any $n\geq 0$, for any $x,y\in B$,
\[\lambda\circ \pi_n(xy)=\sum_{k=0}^n \lambda(\pi_k(x)\pi_{n-k}(y))=\theta_{B,B}\left(\sum_{k=0}^n \lambda\circ \pi_k \otimes \lambda\circ \pi_{n-k}\right)(x\otimes y).\]
This gives that $\vect(\lambda \circ \pi_n\mid n\geq 0)$ is a subcoalgebra of $B^\star$. Moreover, for any $n\geq 0$, $\lambda\circ \pi_n\in B_n^*$, so $\vect(\lambda \circ \pi_n\mid n\geq 0)$ is a subcoalgebra of $B^{\star\gr}$: for any $n\in \N$, $\lambda\circ \pi_n\in B^{\star\gr}$. Finally, for any $n\in \N$,
\[\Delta(\lambda\circ\pi_n)=\sum_{k=0}^n \lambda\circ \pi_k\otimes \lambda\circ \pi_{n-k}.\]
Let $\phi:\ZNSym\longrightarrow B^{\star\gr}$ be the unique algebra morphism such that for any $n\geq 0$, $\phi(\sigma_n)=\lambda\circ \pi_n$. Firstly, 
\[\varepsilon_\Delta\circ \phi(\sigma_n)=\phi(\sigma_n)(1_B)=\lambda\circ \pi_n(1_B)=\delta_{n,0}=\varepsilon_\Delta(\sigma_n).\]
As $\phi$ is an algebra morphism, $\varepsilon_\Delta\circ \phi=\varepsilon_\Delta$.
As $\lambda\circ \pi_n\in B_n^*$ for any $n\in \N$, $\phi$ is homogeneous. Moreover, for any $n\geq 0$,
\begin{align*}
\Delta\circ \phi(\sigma_n)&=\Delta(\lambda\circ\pi_n)=\sum_{k=0}^n \lambda\circ \pi_k\otimes \lambda\circ \pi_{n-k}=\sum_{k=0}^n \phi(\sigma_k)\otimes \phi(\sigma_{n-k})=(\phi\otimes \phi)\circ \Delta(\sigma_n).
\end{align*}
As $\phi$ is an algebra morphism, it is also a coalgebra morphism. For any $x\in B$,
\[\sum_{n=0}^\infty \phi(\sigma_n)(x)=\sum_{n=0}^\infty \lambda\circ \pi_n(x)=\lambda\left(\sum_{n=0}^\infty \pi_n(x)\right)=\lambda(x),\]
so $\iota(\phi)=\lambda$. Therefore, $\iota$ is surjective.
\end{proof}

\subsection{Description of $\ZNSym^{\star\gr}$}

\begin{notation}
\begin{enumerate}
\item Let $\omega=(\omega_1,\ldots,\omega_n)\in \Omega$. We can write
\[\omega=(\underbrace{0,\ldots,0}_{k_0},\omega'_1,\underbrace{0,\ldots,0}_{k_1},\omega'_1,\cdots,\omega'_r,\underbrace{0,\ldots,0}_{k_r}),\]
with $\omega'_1,\ldots,\omega'_r\neq 0$. We put
\begin{align*}
\elim(\omega)&=(\omega'_1,\ldots,\omega'_r),&Z(\omega)&=(k_0,\ldots,k_r).
\end{align*}
For $i\in \{0,\ldots,r\}$, we put $Z_i(\omega)=k_i$.
\item  We denote by $\Omega_{>0}$ the set of elements of $\Omega$ such that all terms are nonzero:
\[\Omega_{>0}=\bigsqcup_{n\in \N} \left(\N_{>0}\right)^n.\]
\item Let $\lambda^{(0)},\ldots,\lambda^{(k)}\in \K^\N$. For $n_0,\ldots,n_k\in \N$, we put
\[\left(\lambda^{(0)}\otimes \cdots \otimes \lambda^{(k)}\right)_{(n_0,\ldots,n_k)}=\lambda^{(0)}_{n_0}\cdots \lambda^{(k)}_{n_k}.\]
This allows us to identify $\left((\K^\N\right)^{\otimes (k+1)}$ with a subspace of $\K^{\N^{k+1}}$. 
\end{enumerate}\end{notation}

\begin{theo}\label{theodescriptionZNSym}
Let $\lambda\in \ZNSym^*$. Then $\lambda\in \ZNSym^{\star\gr}$ if, and only if, there exists a sequence $(\Lambda^\omega)_{\omega\in \Omega_{>0}}$, such that:
\begin{enumerate}
\item For any $\omega\in \Omega_{>0}$, $\Lambda^\omega\in (\K[X]^\star)^{\otimes(\lg(\omega)+1)}$.
\item The support of the sequence  $(\Lambda^\omega)_{\omega\in \Omega_{>0}}$ is finite.
\item For any $\omega\in \Omega$, $\lambda_\omega=\Lambda^{\elim(\omega)}_{Z(\omega)}$.
\end{enumerate}\end{theo}

\begin{proof}
$\Longrightarrow$. We assume that $\lambda\in \ZNSym^{\star\gr}_n$ and we proceed by induction on $n$. If $n=0$, then, by Proposition \ref{prop4.6}, we can take
\[(\Lambda^\emptyset_n)_{n\geq 0}=\left(\lambda_{\underbrace{(0,\ldots,0)}_{n}}\right)_{n\geq 0}\in \K[X]^\star,\]
and $\Lambda^\omega=0$ if $\omega\neq\emptyset$. Let us assume the result at all ranks $<n$, with $n\geq 1$. Let $\omega\in \Omega$. If $\wt(\omega)\neq n$, then $\lambda_\omega=0$, as $\lambda\in \ZNSym^{\star\gr}_n$. Let us now assume that $\wt(\omega)=n$. If $\ell(\elim(\omega))=1$, then $\elim(\omega)=(n)$, and 
\[\omega=(\underbrace{0,\ldots,0}_{Z_0(\omega)},n,\underbrace{0,\ldots,0}_{Z_1(\omega)}).\]
We put
\[(\pi_0\otimes \pi_n\otimes \pi_0)\circ (\Delta\otimes \id)\circ \Delta(\lambda)=\sum_{i=1}^N \lambda'^{(i)}\otimes \lambda''^{(i)}\otimes \lambda'''^{(i)},\]
with for any $i$, $\lambda'^{(i)},\lambda'''^{(i)}\in \ZNSym^{\star\gr}_0\approx \K[X]^\star$, and $\lambda''^{(i)}\in \ZNSym^{\star\gr}_n$. Then
\begin{align*}
\lambda_\omega&=(\Delta\otimes \id)\circ \Delta(\lambda)\left(\sigma_{\underbrace{(0,\ldots,0)}_{Z_0(\omega)}}\otimes \sigma_n \otimes\sigma_{\underbrace{(0,\ldots,0)}_{Z_1(\omega)}}\right)\\
&=(\pi_0\otimes \pi_n\otimes \pi_0)\circ (\Delta\otimes \id)\circ \Delta(\lambda)\left(\sigma_{\underbrace{(0,\ldots,0)}_{Z_0(\omega)}}\otimes \sigma_n \otimes\sigma_{\underbrace{(0,\ldots,0)}_{Z_1(\omega)}}\right)\\
&=\sum_{i=1}^N \lambda'^{(i)}_{Z_0(\omega)} \lambda''^{(i)}_{(n)}\lambda'''^{(i)}_{Z_1(\omega)}.
\end{align*}
We then take
\[\Lambda^{(n)}=\sum_{i=1}^N  \lambda''^{(i)}_{(n)}\left(\lambda'^{(i)}\otimes\lambda'''^{(i)}\right)\in (\K[X]^\star)^{\otimes 2}.\]
If $\ell(\elim(\omega))\geq 2$, there exists $\omega_1,\omega_2$, nonempty, such that $\elim(\omega)=\omega_1\omega_2$. We then can write $\omega=\omega'\omega''$, such that:
\begin{itemize}
\item $\elim(\omega')=\omega_1$ and $\elim(\omega'')=\omega_2$. 
\item The last letter of $\omega_1$ is non zero.
\end{itemize}
There exists $l\in \N$, such that
\begin{align*}
Z(\omega')&=(Z_0(\omega),\ldots,Z_i(\omega),0),&Z(\omega'')&=(Z_{i+1}(\omega),\ldots,Z_l(\omega)),
\end{align*}
where $l=\ell(\elim(\omega))$. We then put
\[\left(\sum_{k=1}^{n-1}\pi_k\otimes \pi_{n-k}\right)\circ \Delta(\lambda)=\sum_{j=1}^N\lambda'^{(j)}\otimes \lambda''^{(j)},\]
with $\lambda'^{(j)}$, $\lambda''^{(j)} \in \ZNSym^{\star\gr}$, homogeneous of degree $<n$. Therefore, we can apply the induction hypothesis to them. We denote by $\Lambda'^{(j)}$ and $\Lambda''^{(j)}$ associated to them. Then
\begin{align*}
\lambda_\omega&=\Delta(\lambda)(s_{\omega'}\otimes s_{\omega''})\\
&=\left(\sum_{k=1}^{n-1}\pi_k\otimes \pi_{n-k}\right)\circ \Delta(\lambda))(s_{\omega'}\otimes s_{\omega''})\\
&=\sum_{j=1}^N {\Lambda'^{(j)}}^{\elim(\omega')}_{(Z_0(\omega),\ldots,Z_i(\omega),0)}{\Lambda''^{(j)}}^{\omega''}_{Z_{i+1}(\omega),\ldots,Z_l(\omega)}.
\end{align*}
For $\omega'=k_1\ldots k_l\in \Omega_{>0}$, of length $\geq 2$, we put
\[\Lambda^{\omega'}=\sum_{i=1}^{l-1}\sum_{j=1}^N  \left((\id^{\otimes i}\otimes \varepsilon_\Delta) \circ {\Lambda'^{(j)}}^{(k_1\ldots k_i)}\right)\otimes {\Lambda'^{(j)}}^{(k_{i+1}\ldots k_l)}.\]
Then 
\[\lambda_\omega=\Lambda^{\elim(\omega)}_{Z(\omega)}.\]

As the $\Lambda'^{(j)}$, $\Lambda''^{(j)}$ have finite supports, this sequence $\Lambda$ has a finite support. Moreover, for any $\omega\in \Omega$,
\[\lambda_\omega=\Lambda^{\elim(\omega)}_{Z(\omega)}.\]

$\Longleftarrow$. Let $\lambda\in \ZNSym^*$ be as stated in the Theorem. As $(\Lambda^\omega)_{\omega\in \Omega_{>0}}$ has a finite support, there exists $N\in \N$, such that if $\omega\in \Omega_{>0}$, of weight $>N$, then $\Lambda^\omega=0$.
Therefore, if $\omega\in \Omega$, of weight $>N$, then $\Lambda^{\elim(\omega)}=0$, so $\lambda_\omega=0$.
As a consequence, $\lambda\in \ZNSym^{\gr}$. 

Let $\omega,\omega'\in \Omega$. Then $\elim(\omega\omega')=\elim(\omega)\elim(\omega')$. If we put
\begin{align*}
Z(\omega)&=(k_0,\ldots,k_m), &Z(\omega')&=(k'_0,\ldots,k'_n),
\end{align*}
then $Z(\omega\omega')=(k_0,\ldots,k_{m-1},k_m+k'_0,k'_1,\ldots,k'_n)$. Therefore,
\begin{align*}
m^*\circ \lambda(s_\omega \otimes s_{\omega'})&=\lambda_{ww'}\\
&=\Lambda^{\elim(\omega)\elim(\omega')}_{(k_0,\ldots,k_{m-1},k_m+k'_0,k'_1,\ldots,k'_n)}\\
&=\sum_{\omega_1,\omega_2\in \Omega_{>0}}\left(\id^{\otimes \ell(\omega_1)}\otimes \Delta \otimes \id^{\otimes \ell(\omega_2)}\right)\circ \Lambda^{\omega_1}_{Z(\omega)}\otimes \Lambda^{\omega_2}_{Z(\omega')}.
\end{align*}
Here $\Delta$ is the coproduct of $\K[X]^\star$. 
As the support of $\Lambda$ is finite, this is a finite sum. Therefore, denoting by $C$ the subspace generated by such elements, we obtain that
\[m^*(C)\subseteq \theta_{\ZNSym,\ZNSym}(C\otimes C).\]
As a consequence, $C$ is a subcoalgebra of $\ZNSym^\star$. Finally, as $C\subseteq \ZNSym^{\gr}$, we obtain that $C\subseteq \ZNSym^{\star\gr}$.
\end{proof}

\begin{remark}
As $\ZNSym_0^\star\subsetneq \ZNSym_0^*$, Lemma \ref{lemmeB0} implies that $\ZNSym^{\star\gr}\subsetneq \ZNSym^\gr$.  We also have $\ZNSym^{\star\gr}\subsetneq \ZNSym^\star$, as shown by the following example. 
Let $\lambda:\ZNSym\longrightarrow \K$ be the character defined by
\begin{align*}
&\forall n\in \N,&\lambda(\sigma_n)&=1.
\end{align*}
As it is a character, its kernel is a 1-codimensional ideal of $\ZNSym$, so $\lambda \in \ZNSym^\star$. However, $\lambda$ does not vanish on any $\ZNSym_n$, so $\lambda\notin \ZNSym^{\star\gr}$.
\end{remark}

\begin{notation}
Let $n\in \N$, $\omega=(k_1,\ldots,k_n)\in \Omega_{>0}$, and $\lambda^{0},\ldots,\lambda^{n}\in \K[X]^\star$. We define a map $\lambda^{0}k_1\lambda^{1}\cdots \lambda^{n-1}k_n\lambda^{n} \in \ZNSym^*$ by
\begin{align*}
&\forall \omega\in \Omega,&(\lambda^{0}k_1\lambda^{1}\cdots \lambda^{n-1}k_n\lambda^{n}) _\omega&=\delta_{(k_1,\ldots,k_n),\elim(\omega)} \lambda^{0}_{Z_0(\omega)}\cdots \lambda^{n}_{Z_n(\omega)},
\end{align*}
where $Z(\omega)=(Z_0(\omega),\ldots,Z_n(\omega))$. By Theorem \ref{theodescriptionZNSym}, the elements of $\ZNSym^{\star\gr}$ are linear spans of such forms. Moreover, we obtained that
\begin{align*}
\Delta(\lambda^{0}k_1\lambda^{1}\cdots \lambda^{n-1}k_n\lambda^{n})&=\sum_{i=0}^n \sum_{\lambda^{(i)}}
\left(\lambda^{0}k_1\lambda^{1}\cdots\lambda^{i-1} k_i{\lambda^{i}}^{(1)}\right)\otimes \left({\lambda^{i}}^{(2)}k_{i+1}\lambda^{i+1}\cdots \lambda^{n-1}k_n\lambda^{n}\right),
\end{align*}
with Sweedler's notation in $\K[X]^\star$ for $\lambda^{(i)}$.
\end{notation}

\begin{notation}
For any $n\in \N$, and any $\alpha_0,\ldots,\alpha_n\in \K$, we can define
\[\ZNSym^{\star\gr}_{\alpha_0,\ldots,\alpha_n}
=\vect\left(\lambda^0 k_1\cdots k_n \lambda^n\mid k_1,\ldots,k_n\in \N_{>0},\: \forall i\in \{0,\ldots,n\}, \: \lambda^i\in \K[X]^\star_{\alpha_i}\right).\]
Then 
\[\ZNSym^{\star\gr}=\bigoplus_{n=0}^\infty\bigoplus_{(\alpha_0,\ldots,\alpha_n)\in \K^{n+1}}\ZNSym^{\star\gr}_{\alpha_0,\ldots,\alpha_n}.\]
Moreover, as $\K[X]^\star_{\alpha}$ is a subcoalgebra of $\K[X]^\star$ for any $\alpha\in \K$, for any $\alpha_0,\ldots,\alpha_n\in \K$,
\begin{align*}
\Delta\left(\ZNSym^{\star\gr}_{\alpha_0,\ldots,\alpha_n}\right)&\subseteq \bigoplus_{i=0}^n\ZNSym^{\star\gr}_{\alpha_0,\ldots,\alpha_i}\otimes \ZNSym^{\star\gr}_{\alpha_i,\ldots,\alpha_n}.
\end{align*}
\end{notation}

\begin{prop}\label{propcharacter}
We define a character $\epsilon$ of $\ZNSym^{\star\gr}$ by
\begin{align*}
&\forall \lambda \in \ZNSym^{\star\gr},&\epsilon(\lambda)&=\sum_{n=0}^\infty \lambda_{(n)}. 
\end{align*}\end{prop}

\begin{proof}
Let $\lambda \in \ZNSym^{\gr}$. We decompose it as the sum of its homogeneous components:
\[\lambda=\sum_{i=0}^N \lambda^i.\]
Then 
\[\epsilon(\lambda)=\sum_{i=0}^N {\lambda^i}_{(i)}.\]
As this sum is finite, $\epsilon$ is well-defined. Let $\lambda,\mu\in \ZNSym^{\gr}$.
\begin{align*}
\epsilon(\lambda\mu)&=\sum_{n=0}^\infty (\lambda\mu)_{(n)}=\sum_{n=0}^\infty \sum_{i=0}^n \lambda_{(i)}\mu_{(n-i)}=\sum_{i=0}^\infty \sum_{j=0}^\infty\lambda_{(i)}\mu_{(j)}=\epsilon(\lambda)\epsilon(\mu). 
\end{align*}
So $\epsilon$ defines a character of $\ZNSym^{\gr}$.
\end{proof}

\begin{remark}
For any $\alpha\in \K\setminus \{0\}$, $\epsilon(\uuline{\alpha})=\uuline{\alpha}_{(0)}=\alpha$. Moreover, $\epsilon(\uuline{X})=\uuline{X}_{(0)}=1$ and $\epsilon\left(\uuline{\partial}^{(n)}\right)=\uuline{\partial}^{(n)}_{(0)}=\delta_{n,1}$. 
Therefore, on $\ZNSym^{\star\gr}_0\approx \K[X]^\star$, $\epsilon$ coincides with the character sharing the same name.
\end{remark}

\subsection{Terminal property of $\ZNSym^{\star\gr}$}

\begin{theo}\label{theoterminalNSym}
Let $B$ be a graded bialgebra, and $\lambda$ be a character of $B$. There exists a unique morphism $\Phi_\lambda:B\longrightarrow \ZNSym^{\star\gr}$ of graded bialgebras, such that $\epsilon\circ \Phi_\lambda=\lambda$.
For any $b\in B$, for any $\omega=(\omega_1,\ldots,\omega_r)\in \N^r$,
\[\Phi_\lambda(b)_\omega=\lambda^{\otimes r}\circ (\pi_{\omega_1}\otimes\cdots\otimes \pi_{\omega_r})\circ \Delta^{(r-1)}(b).\]
\end{theo}

\begin{proof} By Lemmas \ref{lemmebigebre}, \ref{lemmehomogene} and \ref{lemmecharacteresgradues}, 
we have a bijection
\[\Char(B)\longrightarrow \bialg_\gr(\ZNSym,B^{\star\gr})\longrightarrow \bialg_\gr(B,\ZNSym^{\star\gr}).\]
Let us describe this bijection. Let $\lambda\in \Char(B)$, and let $\Psi_\lambda\in \bialg_\gr(\ZNSym,B^{\star\gr})$ defined by $\Phi_\lambda(\sigma_n)=\lambda\circ \pi_n$ for any $n\in \N$.
We put $\Phi_\lambda=\Psi_\lambda^\star$. Let $b\in B$. For any $\omega=(\omega_1,\ldots,\omega_r)\in \Omega$,
\begin{align*}
\Phi_\lambda(b)_\omega&=\Phi_\lambda(x)(s_\omega)\\
&=\Psi_\lambda(s_\omega)(b)\\
&=(\lambda\circ \pi_{\omega_1}*\cdots* \lambda\circ \pi_{\omega_r})(x)\\
&=\lambda^{\otimes r}\circ (\pi_{\omega_1}\otimes\cdots\otimes \pi_{\omega_r})\circ \Delta^{(r-1)}(b).
\end{align*}
Consequently,
\begin{align*}
\epsilon\circ \Phi_\lambda(b)&=\sum_{n=0}^\infty \Phi_\lambda(x)_n=\sum_{n=0}^\infty\lambda\circ \pi_n(x)=\lambda\left(\sum_{n=0}^\infty \pi_n(x)\right)=\lambda(x),
\end{align*}
so $\epsilon\circ \Phi_\lambda=\lambda$.

Let $\Psi\in \bialg_\gr(B,\ZNSym^{\star\gr})$ such that $\epsilon\circ \Psi=\lambda$.
Let $m,n\in \N$. For any $b\in B_n$,
\begin{align*}
\Psi^\star(\sigma_m)(b)&=\Psi(b)_m\\
&=\begin{cases}
\epsilon\circ \Psi(b)\mbox{ if }m=n,\\
0\mbox{ otherwise}
\end{cases}\\
&=\begin{cases}
\lambda(b)\mbox{ if }m=n,\\
0\mbox{ otherwise}
\end{cases}\\
&=\lambda\circ \pi_n(b).
\end{align*}
We used the homogeneity of $\Psi$ for the second equality. Consequently, $\Psi^\star(\sigma_n)=\lambda\circ \pi_n=\Psi_\lambda(\sigma_n)$. As both $\Psi^\star$ and $\Psi_\lambda$ are algebra morphisms, $\Psi^\star=\Psi_\lambda$, which gives $\Psi=\Psi^{\star\star}=\Phi_\lambda$. 
 \end{proof}

\subsection{Greatest cocommutative subcoalgebra of $\ZNSym$}

Let us first recall this classical result:

\begin{prop}
Let $B$ be a bialgebra. It contains a cocommutative subcoalgebra $B^\cocom$, maximal for the inclusion. Moreover, $B^\cocom$ is a subbialgebra of $B$.
\end{prop}

\begin{proof}
Let $\calC$ be the set of cocommutative subcoalgebras of $B$. It is nonempty, it contains for example $\K 1_B$. If $(C_i)_{i\in I}$ is a family of elements of $\calC$, then $\displaystyle \sum_{i\in I}C_i\in \calC$. Therefore, we put
\[B^\cocom=\sum_{C\in \calC} C,\]
and this is an element of $\calC$, maximal for the inclusion. If $C$ and $C'$ belong to $\calC$, then, as $m:B\otimes B\longrightarrow B$ is a coalgebra morphism, $m(C\otimes C')$ is a cocommutative subcoalgebra of $B$, so belongs to $\calC$.
Consequently, $m(C\otimes C')\subseteq B^\cocom$. For $C=C'=B^\cocom$, we obtain that $B^\cocom$ is a subalgebra of $B$. 
\end{proof}

We now describe the greatest cocommutative subcoalgebra $(\ZNSym^{\circledast})^\cocom$ of $\ZNSym^\circledast$, which we simply denote by $\ZSym^\circledast$.

\begin{prop}
Let $\lambda\in \ZNSym^\circledast$. Then $\lambda\in \ZSym^\circledast$ if, and only if,
\begin{align}
\label{eqsym}&\forall n\in \N,\:\forall (k_1,\ldots,k_n)\in \N^n,\: \forall \sigma\in \sym_n,&\lambda_{\left(k_{\sigma(1)},\ldots,k_{\sigma(n)}\right)}&=\lambda_{(k_1,\ldots,k_n)}.
\end{align}
\end{prop}

\begin{proof}
$\Longrightarrow$. Let $\lambda \in \ZSym^\circledast$, $n\in \N$, $(k_1,\ldots,k_n)\in \N^n$, and $\sigma\in \sym_n$. 
\begin{align*}
\lambda_{(k_1,\ldots,k_n)}&=\lambda(\sigma_{k_1}\cdots \sigma_{k_n})\\
&=\theta_{\ZNSym,\ldots,\ZNSym}\circ \Delta^{(n-1)}(\lambda)_{(k_1),\cdots,(k_n)}.
\end{align*}
As $\ZSym^\circledast$ is cocommutative, $\sigma\cdot \Delta^{(n-1)}(\lambda)=\Delta^{(n-1)}(\lambda)$, where we denote by $\sigma\cdot$ the action of $\sigma$ on $(\ZNSym^{\circledast})^{\otimes n}$ by permutation of the tensors. Therefore,
\begin{align*}
\lambda_{(k_1,\ldots,k_n)}&=\theta_{\ZNSym,\ldots,\ZNSym}\circ\sigma\cdot \Delta^{(n-1)}(\lambda)_{(k_1),\cdots,(k_n)}\\
&=\theta_{\ZNSym,\ldots,\ZNSym}\circ \Delta^{(n-1)}(\lambda)_{\left(k_{\sigma(1)}\right),\cdots,\left(k_{\sigma(n)}\right)}\\
&=\lambda_{\left(k_{\sigma(1)},\ldots,k_{\sigma(n)}\right)}.
\end{align*}

$\Longleftarrow$. Let us denote by $C$ the set of $\lambda\in \ZNSym^\circledast$ satisfying the symmetry condition (\ref{eqsym}). Let us prove that $C$ is a cocommutative subcoalgebra of $\ZNSym^\circledast$. 
Let $\lambda \in C$. For any $p$, $q\in \N$, and any $(k_1,\ldots,k_p)\in \N^p$, $(l_1,\ldots,l_q)\in \N^q$, for any $\sigma\in \sym_p$, $\tau\in \sym_q$,
\begin{align*}
\theta_{\ZNSym,\ZNSym}\circ \Delta(\lambda)_{\left(k_{\sigma(1)},\ldots,k_{\sigma(p)}\right),\left(l_{\tau(1)},\ldots,l_{\tau(q)}\right)}
&=\lambda_{\left(k_{\sigma(1)},\ldots,k_{\sigma(p)},l_{\tau(1)},\ldots,l_{\tau(q)}\right)}\\
&=\lambda_{(k_1,\ldots,k_p,l_1,\ldots,l_q)}\\
&=\theta_{\ZNSym,\ZNSym}\circ \Delta(\lambda)_{(k_1,\ldots,k_p),(l_1,\ldots,l_q)}.
\end{align*}
We deduce that $\Delta(\lambda)\in C\otimes C$, so $C$ is a subcoalgebra of $\ZNSym^\circledast$. Moreover, 
\begin{align*}
\theta_{\ZNSym,\ZNSym}\circ \Delta(\lambda)_{(k_1,\ldots,k_p),(l_1,\ldots,l_q)}&=\lambda_{(k_1,\ldots,k_p,l_1,\ldots,l_q)}\\
&=\lambda_{(l_1,\ldots,l_q,k_1,\ldots,k_p)}\\
&=\theta_{\ZNSym,\ZNSym}\circ \Delta(\lambda)_{(l_1,\ldots,l_q),(k_1,\ldots,k_p)}\\
&=\theta_{\ZNSym,\ZNSym}\circ \Delta^{\mathrm{op}}(\lambda)_{(k_1,\ldots,k_p),(l_1,\ldots,l_q)}.
\end{align*}
Therefore, $\Delta(\lambda)=\Delta^{\mathrm{op}}$ for any $\lambda\in C$, so $C$ is a cocommutative subcoalgebra of $\ZNSym^\circledast$. By maximality of $\ZSym^\circledast$, $C\subseteq \ZSym^\circledast$. 
\end{proof}

\begin{prop}
For any element $\lambda \in \ZSym^\circledast$, there exists a sequence $(\lambda_{(k_1,\ldots,k_n)})_{n\in \N, 1\leq k_1\ldots \leq k_n}$ of elements of $\K[X]^\star$, with a finite support, such that
\[\lambda=\sum_{n\in \N} \sum_{(k_1,\ldots,k_n)\in \N^n} \sum \lambda^{(1)}_{\ord(k_1,\ldots,k_n)} k_1\cdots k_n \lambda^{(n+1)}_{\ord(k_1,\ldots,k_n)},\]
where $\ord(k_1,\ldots,k_n)$ is the sequence obtained by rewriting the elements of $(k_1,\ldots,k_n)$ in increasing order, and with Sweedler's notation
\[\Delta^{(n)}(\mu)=\sum \mu^{(1)}\otimes\cdots \otimes \mu^{(n+1)}.\]
\end{prop}

\begin{proof}
Note that $\lambda$ is a linear span of coefficients $\lambda^0k_1\cdots k_n\lambda^n$. For any $(k_1,\ldots,k_n)\in \N^n_{>0}$, we denote by $\Xi(k_1,\ldots,k_n) \in (\K[X]^\star)^{\otimes (n+1)}$ the corresponding element.
The symmetry condition (\ref{eqsym}) for $\lambda$ implies that for any $\omega\in \N^m$, putting $\elim(\omega)=(k_1,\ldots,k_n)$, for any $\sigma\in \sym_n$,
\begin{align}
\nonumber \Xi(k_1,\ldots,k_n)_{(Z_0(\omega),\ldots,Z_n(\omega))}&=\lambda_\omega\\
\nonumber &=\lambda_{(k_{\sigma(1)},\ldots,k_{\sigma_n},\underbrace{0,\ldots,0}_{Z_0(\omega)+\cdots+Z_n(\omega)})}\\
\label{eqsym2}&=\Xi(k_{\sigma(1)},\ldots,k_{\sigma(n)})_{0,\ldots,0,Z_0(\omega)+\cdots+Z_n(\omega)}.
\end{align}
For $n\in \N$ and $1\leq k_1\leq \ldots \leq k_n$, we define $\lambda_{(k_1,\ldots,k_n)}\in \K[X]^\star$ by
\begin{align*}
&\forall p\in \N, &\left(\lambda_{(k_1,\ldots,k_n)}\right)_p=\Xi(k_1,\ldots,k_n)_{0,\ldots,0,p}.
\end{align*}
Then (\ref{eqsym2}) with a good choice of $\sigma$ gives that
\begin{align*}
\Xi(k_1,\ldots,k_n)_{(Z_0(\omega),\ldots,Z_n(\omega))}&=\left(\lambda_{\ord(k_1,\ldots,k_n)}\right)_{Z_0(\omega)+\cdots+Z_n(\omega)}\\
&=\Delta^{(n)}\left(\lambda_{\ord(k_1,\ldots,k_n)}\right)_{(Z_0(\omega),\ldots,Z_n(\omega))}.
\end{align*}
Consequently, for any $\omega\in \Omega$,
\begin{align*}
\lambda_\omega&=\sum_{n\in \N}\sum_{(k_1,\ldots,k_n)\in \N^n} \delta_{\elim(\omega),(k_1,\ldots,k_n)}\Xi(k_1,\ldots,k_n)_{(Z_0(\omega),\ldots,Z_n(\omega))}\\
&=\left(\sum_{n\in \N} \sum_{(k_1,\ldots,k_n)\in \N^n} \sum \lambda^{(1)}_{\ord(k_1,\ldots,k_n)} k_1\cdots k_n \lambda^{(n+1)}_{\ord(k_1,\ldots,k_n)}\right)_\omega,
\end{align*}
which finally proves the result. 
\end{proof}

\begin{prop}
Let $B$ be a cocommutative graded bialgebra, and $\lambda$ be a character of $B$. Then $\Phi_\lambda:B\longrightarrow \ZNSym^\circledast$ takes its values in $\ZSym^\circledast$.
\end{prop}

\begin{proof}
Then $\Phi_\lambda(B)$ is a cocommutative subcoalgebra of $\NSym\circledast$, so is included in $\NSym\circledast$.
\end{proof}

\subsection{Applications to $\QSym$ and $\K[X]^\star$}

Let us apply this to the graded bialgebra $\QSym$, with its character $\epsilon$. 

\begin{prop}\label{prop3.15}
The unique morphism $\Phi_\epsilon:\QSym\longrightarrow\ZNSym^{\star\gr}$ of graded bialgebras, such that $\epsilon\circ \Phi=\epsilon$, is given by
\begin{align*}
&\forall \omega'\in \Omega_{>0},\: \forall \omega\in \Omega,&\Phi(\omega')_\omega=\delta_{\omega',\elim(\omega)}.
\end{align*}
In other words, for $\omega=(\omega_1,\ldots,\omega_n)\in \N_{>0}^n$,
\[\Phi_\epsilon(\omega_1,\ldots,\omega_n)=\underline{1}\omega_1\underline{1}\cdots\underline{1}\omega_n\underline{1}.\]
\end{prop}

\begin{proof}
The proof of Theorem \ref{theoterminalNSym} shows that, putting $\omega=(\omega_1,\ldots,\omega_r)$ and
$\omega'=(\omega'_1,\ldots,\omega'_s)$,
\begin{align*}
\Phi_\epsilon(\omega')_\omega&=\epsilon^{\otimes r}\circ(\pi_{\omega_1}\otimes\cdots\otimes \pi_{\omega_r})\circ \Delta^{(r-1)}(\omega')\\
&=\sum_{\omega'=\omega'_1\cdots\omega'_r}\epsilon^{\otimes r}\circ(\pi_{\omega_1}\otimes\cdots\otimes \pi_{\omega_r})(\omega'_1\otimes \cdots \otimes \omega'_r)\\
&=\begin{cases}
1\mbox{ if }\omega=(0,\ldots,0,\omega'_1,0,\ldots,0,\omega'_s,0,\ldots,0)\\
0\mbox{ otherwise}
\end{cases}\\
&=\delta_{\omega',\elim(\omega)}. \qedhere
\end{align*}\end{proof}

Proposition \ref{prop3.15} easily implies that $\Phi_\epsilon$ is injective. Therefore:

\begin{defi}
We denote by $\QSym'$ the subbialgebra $\Phi_\epsilon(\QSym)$ of $\ZNSym^{\star\gr}$.
It is isomorphic to $\QSym$ through $\Phi_\epsilon$.
\end{defi}

\begin{lemma}\label{lemmeQSym}
Let $\lambda\in \ZNSym^{\star\gr}$. Then $\lambda\in \QSym$ if, and only if, for any $\omega\in \Omega$, $\lambda_\omega=\lambda_{\elim(\omega)}$.
\end{lemma}

\begin{proof}
$\Longrightarrow$. It is enough to prove it for $\lambda=\Phi_\epsilon(\omega')$, with $\omega'\in \Omega_{>0}$. Let $\omega\in \Omega$.
\begin{align*}
\Phi_\epsilon(\omega')_\omega&=\delta_{\omega',\elim(\omega)}=\delta_{\omega',\elim\circ\elim(\omega)}=\Phi_\epsilon(\omega')_{\elim(\omega)},
\end{align*}
as $\elim\circ\elim=\elim$.

$\Longleftarrow$. For any $\omega'\in \Omega_{>0}$, let us put $\alpha_{\omega'}=\lambda_{\omega'}\in \K$.
As $\lambda\in \ZNSym^{\star\gr}$, there exists $N\in \N$ such that, if $\wt(\omega')>N$, then $\alpha_{\omega'}=0$.
Consequently, the sequence $(\alpha_{\omega'})_{\omega'\in \Omega_{>0}}$ is finitely supported.
Let $\omega\in \Omega$. By hypothesis, 
\begin{align*}
\lambda_\omega&=\lambda_{\elim(\omega)}=\alpha_{\elim(\omega)}
=\sum_{\omega'\in \Omega_{>0}}\alpha_{\omega'}\delta_{\omega',\elim(\omega)}
=\Phi_\epsilon\left(\sum_{\omega'\in \Omega_{>0}}\alpha_{\omega'}\omega'\right)_\omega,
\end{align*}
so $\lambda=\Phi_\epsilon\left(\displaystyle\sum_{\omega'\in \Omega_{>0}}\alpha_{\omega'}\omega'\right)\in \QSym'$.
\end{proof}

\begin{prop}\label{propQSym}
Let $B$ be a graded bialgebra,  and let $\lambda$ be a character of $B$.Then $\Phi_\lambda(B)\subseteq \QSym'$ if, and only if, for any $b\in B_0$, $\lambda(b)=\varepsilon_\Delta(b)$.
\end{prop}

\begin{proof}
$\Longrightarrow$. Let $b\in B_0$. Then $\Phi_\lambda(b)\in\QSym'_0=\Phi_\epsilon(\QSym_0)$, by homogeneity of $\Phi_\epsilon$. Hence, as $\QSym_0$ is one-dimensional, there exists $\alpha\in \K$, such that $\Phi_\lambda(b)=\alpha \underline{1}$. Consequently, 
\[\lambda(b)=\epsilon\circ \Phi_\lambda(b)=\alpha\lambda(\underline{1})=\alpha=\varepsilon_\Delta(b),\]
as $\varepsilon_\Delta\circ \Phi_\lambda=\varepsilon_\Delta$.

$\Longleftarrow$. Let $a\in B_n$, with $n\in \N$. Then 
\begin{align*}
\lambda\circ \pi_0(b)&=\begin{cases}
\lambda(a)\mbox{ if }n=0,\\
0\mbox{ otherwise}
\end{cases}\\
&=\begin{cases}
\varepsilon_\Delta(a)\mbox{ if }n=0,\\
0\mbox{ otherwise}
\end{cases}\\
&=\varepsilon_\Delta(a),
\end{align*}
so $\lambda\circ \pi_0=\varepsilon_\Delta$.

Let $\omega=(\omega_1,\cdots,\omega_n)\in \N^n$. Let us assume that $\omega_i=0$. Let $b\in B$.
\begin{align*}
\Phi_\lambda(b)_\omega&=\lambda^{\otimes n}\circ (\pi_{\omega_1}\otimes\cdots \otimes \pi_{\omega_n})\circ \Delta^{(n-1)}(b)\\
&=(\lambda\circ \pi_{\omega_1}\otimes \cdots \otimes \lambda \circ \pi_{\omega_{i-1}}
\otimes \lambda \circ \pi_0\otimes \lambda \circ \pi_{\omega_{i+1}}\otimes \cdots \otimes \lambda \circ \pi_{\omega_n})\circ \Delta^{(n-1)}(b)\\
&=(\lambda\circ \pi_{\omega_1}\otimes \cdots \otimes \lambda \circ \pi_{\omega_{i-1}}
\otimes \varepsilon_\Delta\otimes \lambda \circ \pi_{\omega_{i+1}}\otimes \cdots \otimes \lambda \circ \pi_{\omega_n})\circ \Delta^{(n-1)}(b)\\
&=(\lambda\circ \pi_{\omega_1}\otimes \cdots \otimes \lambda \circ \pi_{\omega_{i-1}}
\otimes \lambda \circ \pi_{\omega_{i+1}}\otimes \cdots \otimes \lambda \circ \pi_{\omega_n})\circ \Delta^{(n-2)}(b)\\
&=\Phi_\lambda(b)_{\omega_1,\cdots,\omega_{i-1},\omega_{i+1},\ldots,\omega_n}(b).
\end{align*}
Iterating, we obtain that $\Phi_\lambda(b)_\omega=\Phi_\lambda(b)_{\elim(\omega)}$.
By Lemma \ref{lemmeQSym}, $\Phi_\lambda(b)\in \QSym'$.
\end{proof}

\begin{prop}
Let $B$ be a graded bialgebra. The following conditions are equivalent:
\begin{enumerate}
\item For any character $\lambda\in B$, $\Phi_\lambda(B)\subseteq \QSym'$.
\item The algebra $B_0$ has a unique character.
\end{enumerate}
\end{prop}

\begin{proof}
$1.\Longrightarrow 2$. Let $\mu$ be a character of $B_0$. We defined a character $\mu'$ of $B$ as follows:
\begin{align*}
&\forall n\in N,\: \forall b\in B_n,&\mu'(b)&=\begin{cases}
\mu(b)\mbox{ if }n=0,\\
0\mbox{ otherwise}.
\end{cases}
\end{align*}
By Proposition \ref{propQSym}, $\Phi_{\mu'}(B)\subseteq \QSym'$, so $\mu'_{\mid B_0}=\mu={\varepsilon_\Delta}_{\mid B_0}$.
So $B_0$ has a unique character, namely ${\varepsilon_\Delta}_{\mid B_0}$.

$2.\Longrightarrow 1$. As ${\varepsilon_\Delta}_{\mid B_0}$ is a character of $B_0$, it is the unique character of $B_0$.
Let $\lambda$ be a character of $B$. Its restriction to $B_0$ is a character of $B_0$, so $\lambda_{\mid B_0}={\varepsilon_\Delta}_{\mid B_0}$. By Proposition \ref{propQSym}, $\Phi_\lambda(B)\subseteq \QSym'$.
\end{proof}

\begin{remark}
We can recover in this way Aguiar, Bergeron and Sottile's theorem \cite{Aguiar2006-2}: if $B_0$ is one-dimensional, it has only one character, and any homogeneous bialgebra morphism from $B$ to $\ZNSym^{\star\gr}$ takes its values in $\QSym'$.
But this is not the only cases. Take for example a bialgebra $B$, such that $B_0=\K G$, where $G$ is a group, equal to its derived group $G'$. Any character $\lambda$ of $G$ is equal to $1$ on $G'$, so $B_0$ has a unique character, taking the value 1 on any element of $G$.  
\end{remark}

Let us now apply Theorem \ref{theoterminal} to $\ZNSym^{\star\gr}$, with the character $\epsilon$.

\begin{prop}
The unique bialgebra morphism $\phi_\epsilon$ from $\ZNSym^{\star\gr}$ to $\K[X]^\star$, such that $\epsilon\circ\phi_\epsilon=\epsilon$, is given by
\begin{align*}
&\forall \lambda\in \ZNSym^{\star\gr},&\phi_\epsilon(\lambda)&=\left(\sum_{\omega\in \N^n}\lambda_\omega\right)_{n\in \N}.
\end{align*}
It is surjective. \end{prop}

\begin{proof}
By Theorem \ref{theoterminal}, for any $n\geq 0$,
\begin{align*}
\phi_\epsilon(\lambda)_n&=\epsilon^{\otimes n}\circ \Delta^{(n-1)}(\lambda)=\sum_{x_1,\ldots,x_n\in \N}\Delta^{(n-1)}(\lambda)_{(x_1),\ldots,(x_n)}=\sum_{x_1,\ldots,x_n\in \N} \lambda_{(x_1,\ldots,x_n)}=\sum_{\omega\in \N^n}\lambda_\omega.
\end{align*}
In particular, if $\alpha\in \K\setminus \{0\}$, and if $n\geq 1$,
\begin{align*}
\phi_\epsilon(\uuline{\alpha})&=\underline{\alpha},&
\phi_\epsilon(\uuline{X})&=\underline{X},&
\phi_\epsilon\left(\uuline{\partial}^{(n)}\right)&=\partial^{(n)}.
\end{align*}
Consequently, $\phi_\epsilon$ is surjective.
\end{proof}

\begin{remark}
Let $\omega'=(\omega_1,\ldots,k_m)\in \Omega_{>0}$, $\lambda^0,\ldots,\lambda^m\in \K[X]^\star$. We put
\[\lambda=\phi_\epsilon\left(\lambda^0k_1\cdots k_m\lambda^m\right).\]
For any $n\in \N$,
\begin{align*}
\lambda_n&=\sum_{i_0+\cdots+i_m=n-m}{\lambda^0k_1\cdots k_m\lambda^m}_{(0^{i_0},k_1,\ldots,k_m,0^{i_m})}+0=\sum_{i_0+\cdots+i_m=n-m}\lambda^0_{i_0}\cdots \lambda^m_{i_m}.
\end{align*}
In term of generating series,
\[\sum_{k=0}^\infty \lambda_nX^n=X^m\left(\sum_{n=0}^\infty \lambda^0_nX^n\right)\cdots\left(\sum_{n=0}^\infty \lambda^m_nX^n\right).\]
\end{remark}

\begin{remark}
Let $B$ be a graded bialgebra, and $\lambda$ be a character of $B$. By composition, $\phi_\epsilon\circ \Phi_\lambda$ is a bialgebra morphism from $B$ to $\K[X]^\star$, and 
\[\epsilon\circ \phi_\epsilon\circ \Phi_\lambda=\epsilon\circ \Phi_\lambda=\lambda.\]
By unicity in Theorem \ref{theoterminal}, $\phi_\epsilon\circ \Phi_\lambda=\phi_\lambda$.
\end{remark}

\section{Double bialgebraic aspects}

\subsection{A second product on $\ZNSym$}

\begin{prop}\label{prop4.1}
For any $n\in \N$, we denote by $\pi_n:\ZNSym\longrightarrow \ZNSym_n$ the canonical projection.  We consider the algebra morphism
\begin{align*}
\Theta&:\left\{\begin{array}{rcl}
\ZNSym&\longrightarrow&(\Endo(\ZNSym),*)\\
\sigma_n&\longmapsto&\pi_n,
\end{array}\right.\end{align*}
where $*$ is the convolution product associated to the product $m$ and the coproduct $\Delta$ of $\ZNSym$. For any $x,y\in \ZNSym$, we put
\[x\diamond y=\Theta(x)(y).\]
Then $(\ZNSym,\diamond,\Delta)$ is a bialgebra, without a unit.
\end{prop}

Let us start with a Lemma:

\begin{lemma}\label{lemmadoubledual}
Let $x$, $y$, $z\in \ZNSym$. With Sweedler's notation,
\[(xy)\diamond z=\sum_z \left(x\diamond z^{(1)}\right)\left(y\diamond z^{(2)}\right).\]
\end{lemma}

\begin{proof}
By definition of $\diamond$,
\begin{align*}
(xy)\diamond z&=\Theta(xy)(z)\\
&=(\Theta(x)*\Theta(y))(z)\\
&=\sum_z \Theta(x)\left(z^{(1)}\right)\Theta(y)\left(z^{(2)}\right)\\
&=\sum_z \left(x\diamond z^{(1)}\right)\left(y\diamond z^{(2)}\right). \qedhere
\end{align*}
\end{proof}

\begin{proof}(Proposition \ref{prop4.1}). Let us firstly observe that for any $x\in \ZNSym$, for any $n\in \N$,
\begin{align*}
1\diamond x&=\varepsilon_\Delta(x)1,&\sigma_n\diamond x&=\pi_n(x).
\end{align*}

\textit{First step}. Let us prove that $\varepsilon$ is compatible with $\diamond$. 
Let us consider 
\[A=\{x\in \ZNSym\mid \forall y\in \ZNSym,\: \varepsilon_\Delta(x\diamond y)=\varepsilon_\Delta(x)\varepsilon_\Delta(y)\}.\]
For any $y\in \ZNSym$,
\[1\diamond y\varepsilon_\Delta(y)\varepsilon_\Delta(1)=\varepsilon_\Delta(1)\varepsilon_\Delta(y).\]
So $1\in A$. Let $n\geq 0$. For any $x\in \ZNSym$,
\begin{align*}
\varepsilon_\Delta(\sigma_n\diamond x)&=\varepsilon_\Delta\circ \pi_n(x)=\delta_{n,0}\varepsilon_\Delta(x)=\varepsilon_\Delta(\sigma_n)\varepsilon_\Delta(x),
\end{align*}
so $\sigma_n\in A$. Let $x$, $y\in A$. For any $z\in \ZNSym$,
\begin{align*}
\varepsilon_\Delta(xy\diamond z)&=\varepsilon_\Delta\left(\sum_z  \left(x\diamond z^{(1)}\right)\left(y\diamond z^{(2)}\right)\right)\\
&=\sum_z  \varepsilon_\Delta\left(x\diamond z^{(1)}\right)\varepsilon_\Delta\left(y\diamond z^{(2)}\right)\\
&=\sum_z \varepsilon_\Delta(x)\varepsilon_\Delta\left(z^{(1)}\right)\varepsilon_\Delta(y)\varepsilon_\Delta\left(z^{(2)}\right)\\
&=\varepsilon_\Delta(xy)\varepsilon_\Delta(z).
\end{align*}
So $y'\in A$. We prove that $A$ is a subalgebra of $\ZNSym$ that contains all the $\sigma_n$'s, so $A=\ZNSym$.

\textit{Second step}. Let us prove that $\diamond$ is compatible with $\Delta$. We put
\[A'=\{x\in \ZNSym\mid \forall y\in \ZNSym, \Delta(x\diamond y)=\Delta(x)\diamond \Delta(y)\}.\]
Firstly, for any $x\in \ZNSym$,
\[\Delta(1\diamond x)=\varepsilon_\Delta(x)1\otimes 1=\sum_x\varepsilon_\Delta\left(x^{(1)}\right)1\otimes \varepsilon_\Delta\left(x^{(2)}1\right)=(1\otimes 1)\diamond \Delta(x),\]
so $1\in A'$. Let $n\geq 0$. Let $n\in \N$. By homogeneity of $\Delta$, for any $x\in \ZNSym$,
\begin{align*}
\Delta(\sigma_n \diamond x)&=\Delta\circ \pi_n(y)=\sum_{k=0}^n (\pi_k\otimes \pi_{n-k})\circ \Delta(x)=\sum_{k=0} (\sigma_k\otimes \sigma_{n-k})\diamond\Delta(x)=\Delta(\sigma_n)\diamond \Delta(x),
\end{align*}
so $\sigma_n \in A'$. Let $x$, $y\in A'$. For any $z\in \ZNSym$,
\begin{align*}
\Delta(xy\diamond z)&=\Delta\left(\sum_z \left(x\diamond z^{(1)}\right)\left(y\diamond z^{(2)}\right)\right)\\
&=\sum_z \Delta\left(x\diamond z^{(1)}\right)\Delta\left(y\diamond z^{(2)}\right)\\
&=\sum_x \sum_y\sum_z \left(x^{(1)}\diamond z^{(1)}\right) \left(y^{(1)}\diamond z^{(3)}\right)\otimes  \left(x^{(2)}\diamond z^{(2)}\right) \left(y^{(2)}\diamond z^{(4)}\right)\\
&=\sum_x \sum_y\sum_z \left(x^{(1)}\diamond z^{(1)}\right) \left(y^{(1)}\diamond z^{(2)}\right)\otimes  \left(x^{(2)}\diamond z^{(3)}\right) \left(y^{(2)}\diamond z^{(4)}\right)\\
&=\sum_x \sum_y\sum_z\left(x^{(1)}y^{(1)}\right)\diamond z^{(1)}\otimes \left(x^{(2)}y^{(2)}\right)\diamond z^{(2)}\\
&=(\Delta(x)\Delta(y))\diamond \Delta(z)\\
&=\Delta(xy)\diamond \Delta(z).
\end{align*}
We used the cocommutativity of $\ZNSym$ for the fourth equality. Therefore, $xy\in A'$. We proved that $A'$ is a subalgebra of $\ZNSym$ that contains all the $\sigma_n$'s, so $A'=\ZNSym$.

\textit{Last step}. Let us prove that $\diamond$ is associative. We consider 
\[A''=\{x\in \ZNSym\mid \forall y,z\in \ZNSym,\: x\diamond (y\diamond z)=(x\diamond y)\diamond z\}.\]
For any $x$, $y\in \ZNSym$,
\[1\diamond (x\diamond y)=\varepsilon_\Delta(x\diamond y)1=\varepsilon_\Delta(x)\varepsilon_\Delta(y)1=(1\diamond x)\diamond y,\]
so $1\in A''$.  We put
\[A'''=\{x\in \ZNSym\mid \forall n\in \N,\:\forall y\in \ZNSym,\: \sigma_n\diamond (x\diamond y)=(\sigma_n\diamond x)\diamond y\}.\]
For any $x\in \ZNSym$, for any $n\in \N$,
\begin{align*}
\sigma_n\diamond (1\diamond x)&= \varepsilon_\Delta(x)\sigma_n\diamond 1=\varepsilon_\Delta(x)\pi_n(1)=\varepsilon_\Delta(x)\delta_{n,0},
\end{align*}
whereas
\begin{align*}
(\sigma_n\diamond 1)\diamond x&=\pi_n(1)\diamond x=\delta_{n,0}1\diamond x=\delta_{n,0}\varepsilon_\Delta(x),
\end{align*}
so $1\in A'''$. Let $x$, $y\in A_n''$. For any $z\in \ZNSym$, for any $n\in \N$,
\begin{align*}
(\sigma_n\diamond xy')\diamond z&=\pi_n(xy)\diamond z\\
&=\sum_{k=0}^n \pi_k(x)\pi_{n-k}(y)\diamond z\\
&=\sum_{k=0}^n \sum_z\left(\pi_k(x)\diamond z^{(1)}\right)\left(\pi_{n-k}(y)\diamond z^{(2)}\right)\\
&=\sum_{k=0}^n \sum_z\left((\sigma_k\diamond x)\diamond z^{(1)}\right)\left((\sigma_{n-k}\diamond y)\diamond z^{(2)}\right)\\
&=\sum_{k=0}^n \sum_z\left(\sigma_k\diamond \left(x\diamond z^{(1)}\right)\right)\left(\sigma_{n-k}\diamond \left(y\diamond z^{(2)}\right)\right)\\
&=\sum_{k=0}^n \sum_z\pi_k\left(x\diamond z^{(1)}\right)\pi_{n-k}\left(y\diamond z^{(2)}\right)\\
&=\pi_n\left(\sum_z \left(x\diamond z^{(1)}\right)\left(y\diamond z^{(2)}\right)\right)\\
&=\pi_n(xy\diamond z)\\
&=\sigma_n\diamond (xy\diamond z).
\end{align*}
We used the homogeneity of the product for the second and sixth equalities. So $xy\in A'''$. As a conclusion, $A'''=\ZNSym$, which implies that $\sigma_n\in A''$ for any $n\geq 0$. Let $x$,$y\in A''$.  For any $z$, $t\in \ZNSym$,
\begin{align*}
(xy\diamond z)\diamond t&=\sum_z\left(\left(x\diamond z^{(1)}\right)\left(y\diamond z^{(2)}\right)\right)\diamond t\\
&=\sum_z\sum_t\left(\left(x\diamond z^{(1)}\right)\diamond t^{(1)}\right)\left(\left(y\diamond z^{(2)}\right)\diamond t^{(2)}\right)\\
&=\sum_z\sum_t\left(x\diamond \left(z^{(1)}\diamond t^{(1)}\right)\right)\left(y\diamond \left(z^{(2)}\diamond t^{(2)}\right)\right)\\
&=\sum_{z\diamond t} \left(x\diamond (z\diamond t)^{(1)}\right)\left(y\diamond (z\diamond t)^{(2)}\right)\\
&=xy\diamond (z\diamond t).
\end{align*}
We use the second step for the fourth equality. We obtain that $xy\in A''$. As a conclusion, $A''=\ZNSym$, and $\diamond$ is associative. 
\end{proof}

Let us give a combinatorial description of this product $\diamond$. We need for this some notations.

\begin{notation}
Let $M\in \calM_{l,k}(\N)$. We put
\[\sigma_M=\sigma_{M_{11}}\cdots \sigma_{M_{l1}}\cdots \sigma_{M_{1k}}\cdots \sigma_{M_{lk}} \in \ZNSym.\]
In other words, the coefficients of $M$, are read from position $(1,1)$ to $(l,k)$, column after column, from top to bottom in each column. For example, for $(l,k)=(3,4)$,
\begin{align*}
\sigma_M&=\sigma_{M_{11}}\sigma_{M_{21}}\sigma_{M_{31}}\sigma_{M_{12}}\sigma_{M_{22}}\sigma_{M_{32}}
\sigma_{M_{13}}\sigma_{M_{23}}\sigma_{M_{33}}\sigma_{M_{14}}\sigma_{M_{24}}\sigma_{M_{34}}.
\end{align*}
\end{notation}

\begin{prop}\label{prop3.19}
Let $\omega\in \N^k$ and $\omega'\in \N^l$. We consider $\omega$ and $\omega'$ has row vectors. Then
\[\sigma_\omega\diamond \sigma_{\omega'}=\sum_{\substack{M\in \calM_{l,k}(\N),\\ (1\cdots 1)M=\omega,\\
(1\cdots 1)M^\top=\omega'}} \sigma_M.\]
\end{prop}

\begin{proof}
We put $\omega=(n_1,\ldots,n_k)$ and $\omega'=(n'_1,\ldots,n'_l)$.
\begin{align*}
\sigma_\omega\diamond \sigma_{\omega'}&=\Theta(\sigma_{n_1}\ldots \sigma_{n_k})(\sigma_{\omega'})\\
&=\pi_{n_1}*\cdots*\pi_{n_k}(\sigma_{\omega'})\\
&=m^{(k-1)}\circ(\pi_{n_1}\otimes\cdots\otimes\pi_{n_k})\circ\Delta^{(k-1)}(\sigma_{\omega'})\\
&=\sum_{\omega'=\omega'_1+\cdots+\omega'_k} \pi_{n_1}(\sigma_{\omega'_1})\cdots\pi_{n_k}(\sigma_{\omega'_k})\\
&=\sum_{\substack{\omega'=\omega'_1+\cdots+\omega'_k,\\
\begin{pmatrix}
\omega'_1\\
\vdots\\
\omega'_k
\end{pmatrix}\begin{pmatrix}
1\\ \vdots\\1
\end{pmatrix}=\begin{pmatrix}
\omega_1\\
\vdots\\
\omega_k
\end{pmatrix}}} \sigma_{\omega'_1}\cdots \sigma_{\omega'_k}\\
&=\sum_{\substack{M\in \calM_{l,k}(\N),\\ (1\cdots 1)M=\omega,\\
(1\cdots 1)M^\top=\omega'}} \sigma_M. \qedhere
\end{align*}
\end{proof}

\begin{remark}
Taking the quotient by the ideal generated by $\sigma_0-1$, we recover Solomon's Mackey formula in the descent algebra \cite{Solomon1976,Willigenburg1998}.
\end{remark}

\begin{example}
Let $i,j,k,l,m,n\in \N$.
\begin{align*}
\sigma_m\diamond \sigma_n&=\delta_{m,n} \sigma_n,\\
\sigma_k\sigma_l\diamond \sigma_m&=\delta_{k+l,m} \sigma_k\sigma_l,\\
\sigma_m\diamond \sigma_k\sigma_l&=\delta_{k+l,m} \sigma_k\sigma_l,\\
\sigma_i\sigma_j\diamond \sigma_k\sigma_l&=\delta_{i+j,k+l}\sum_{p=\max(l-i,0)}^{\min(j,l)}\sigma_{i-l+p}\sigma_{l-p}\sigma_{j-p}\sigma_p.
\end{align*}
These terms correspond to the matrices
\begin{align*}
&(m)\mbox{ if }m=n,\\
&\begin{pmatrix}
k&l
\end{pmatrix}\mbox{ if }k+l=m,\\
&\begin{pmatrix}
k\\l
\end{pmatrix}\mbox{ if }k+l=m,\\
&\begin{pmatrix}
i-l-p&j-p\\
l-p&p
\end{pmatrix}\mbox{ for }\max(l-i,0)\leq p\leq \min(j,l)\mbox{ if }i+j=k+l.
\end{align*}
This product $\diamond$ is not commutative. For example,
\begin{align*}
\sigma_1\sigma_2\diamond \sigma_2\sigma_1&=\sigma_0\textcolor{red}{\sigma_1\sigma_2}\sigma_0+\sigma_1\textcolor{red}{\sigma_0\sigma_1}\sigma_1,&
\sigma_2\sigma_1\diamond \sigma_1\sigma_2&=\sigma_0\textcolor{red}{\sigma_2\sigma_1}\sigma_0+\sigma_1\textcolor{red}{\sigma_1\sigma_0}\sigma_1.
\end{align*}
\end{example}

\begin{lemma}\label{lemmediamond}
\begin{enumerate}
\item For any $k,l\in \N$, $\sigma_0^k\diamond \sigma_0^l=\sigma_0^{kl}$.
\item For any $n\in \N$, for any $x\in \ZNSym$, $\sigma_n\diamond x=x\diamond \sigma_n=\pi_n(x)$.

\item Let $x,y\in \ZNSym$, homogeneous of different degrees. Then $x\diamond y=0$. 
\item Let $x,y\in \ZNSym$. Then $\uuline{1}(x\diamond y)=\uuline{1}(x)\uuline{1}(y)$.
\end{enumerate}\end{lemma}

\begin{proof}
1. Let $M\in \calM_{l,k}(\N)$ such that $(1\cdots 1)M=(0\cdots 0)$ and $(1\cdots 1)M^\top=(0\cdots 0)$. Then $M$ is the zero matrix $0_{l,k}$. Therefore, $\sigma_0^k\diamond \sigma_0^l=\sigma_{0_{k,l}}=\sigma_0^{kl}$.

2. By definition of $\diamond$, $\sigma_n\diamond x=\Theta(\sigma_n)(x)=\pi_n(x)$. 
 We assume that $x=\sigma_\omega$, with $\omega\in \N^k$. If $\wt(\omega)=n$, the unique matrix $M\in \calM_{1,k}(\N)$, such that $M=\omega$ and $(1\cdots 1)M^\top=(n)$, is $\omega$. Otherwise, there is no such matrix. Therefore, 
\[x\diamond \sigma_n=\delta_{n,0}\sigma_\omega=\pi_n(x).\]

3. Let $\omega$ and $\omega'\in \Omega$, of respective length $k$ and $l$, such that $\sigma_\omega\diamond \sigma_{\omega'}\neq 0$. There exists $M\in M_{l,k}(\N)$, such that $(1\cdots 1)M=\omega$ and $(1\cdots 1)M^\top=\omega'$. 
Then 
\begin{align*}
\wt(\omega)&=\omega\begin{pmatrix}
1\\ \vdots\\ 1
\end{pmatrix}=(1\cdots 1)M\begin{pmatrix}
1\\ \vdots\\ 1
\end{pmatrix}=(1\cdots 1)\omega'^\top= \wt(\omega').
\end{align*}
Therefore, if $x$ and $y$ are homogeneous of different degree, $x\diamond y=0$. 

4. Recall that for any $(k_1,\ldots,k_n)\in \N^n$,
\[\uuline{1}(\sigma_{k_1}\cdots \sigma_{k_n})=\begin{cases}
1\mbox{ if }k_1=\cdots=k_n=0,\\
0\mbox{ otherwise}.
\end{cases}\]
Let us assume that $x$ and $y$ are homogeneous, of respective degrees $k$ and $l$. Then $x\diamond y$ is zero (if $k\neq l$) or is homogeneous of degree $k$ if $k=l$. In all cases, if $k\neq 0$ or $l\neq 0$,
\[\uuline{1}(x\diamond y)=\uuline{1}(x)\uuline{1}(y)=0.\]
Let us assume that $k=l=0$. We can assume that $x=\sigma_0^p$ and $y=\sigma_0^q$. The unique matrix $M$ appearing in the sum in Proposition \ref{prop3.19} is the $0$ matrix, so $x\diamond y=\sigma_0^{pq}$. Therefore,
\[\uuline{1}(x\diamond y)=\uuline{1}(x)\uuline{1}(y)=1. \qedhere\]
\end{proof}

\subsection{A second coproduct on $\ZNSym^{\star\gr}$}

\begin{defi}\label{defi4.4}
We denote by $\ZNSym^\bigcirc$ the Sweedler dual of $(\ZNSym,\diamond)$. It is a non counitary coalgebra, whose coproduct is denoted by $\delta$.  
\end{defi}

\begin{prop}\label{propdualdouble}
We denote by $\ZNSym^{\circledast}$ the greatest double subcoalgebra (for both coproducts) included in $\ZNSym^{\star\gr}\cap \ZNSym^\bigcirc$.  
Then $\ZNSym^{\circledast}$ is a graded double bialgebra, and for any $n\in \N$,
\[\delta(\ZNSym^{\circledast}_n)\subseteq \ZNSym^{\circledast}_n\otimes \ZNSym^{\circledast}_n.\]
\end{prop}

\begin{proof}
\textit{First step}. We consider
\[\calC=\{C\subseteq \ZNSym^{\star\gr}\cap \ZNSym^\bigcirc\mid \Delta(C)\subseteq C\otimes C,\: \delta(C)\subseteq C\otimes C\}.\]
Lemma \ref{lemmediamond} (fourth item) proves that $\uuline{1}$ is a character of $(\ZNSym,\diamond)$. Consequently, $\uuline{1}\in \ZNSym^\bigcirc$ and $\delta(\uuline{1})=\uuline{1}\otimes \uuline{1}$. 
As $\uuline{1}\in \ZNSym^{\star\gr}$ and $\Delta(\uuline{1})=\uuline{1}\otimes \uuline{1}$, we obtain that $\K\uuline{1}\in \calC$, which is consequently non empty.

Let $(C_i)_{i\in I}$ be a family of elements of $\calC$. Then
\begin{align*}
\Delta\left(\sum_{i\in I}C_i\right)&\subseteq \sum_{i\in I}\Delta(C_i)\subseteq \sum_{i\in I} C_i\otimes C_i\subseteq \left(\sum_{i\in I} C_i\right)\otimes  \left(\sum_{i\in I} C_i\right),\\
\delta\left(\sum_{i\in I}C_i\right)&\subseteq \sum_{i\in I}\delta(C_i)\subseteq \sum_{i\in I} C_i\otimes C_i\subseteq \left(\sum_{i\in I} C_i\right)\otimes  \left(\sum_{i\in I} C_i\right),
\end{align*}
so $\displaystyle \sum_{i\in I}C_i\in \calC$. Consequently, $\calC$ contains a greatest element $\ZNSym^{\circledast}$, namely
\[\ZNSym^{\circledast}=\sum_{C\in \calC}C.\]
By construction, it is a subcoalgebra of $\ZNSym^{\star\gr}$ (for $\Delta$) and of $\ZNSym^\bigcirc$ (for $\delta$).

\textit{Second step}.
Let us prove that $\ZNSym^{\circledast}$ is a subalgebra of $\ZNSym^*$.
We already proved that the unit $\uuline{1}$ belongs to $\ZNSym^{\circledast}$.
Let $C$, $C'\in \calC$. Then, as both $\Delta$ and $\delta$ are compatible with the product of $\ZNSym^*$,
\begin{align*}
\Delta(CC')&\subseteq \Delta(C)\Delta(C')\subseteq (C\otimes C)(C'\otimes C')\subseteq CC'\otimes CC',\\
\delta(CC')&\subseteq \delta(C)\delta(C')\subseteq (C\otimes C)(C'\otimes C')\subseteq CC'\otimes CC',
\end{align*}  
so $CC'\in \calC$. Taking $C=C'=\ZNSym^{\circledast}$, $\ZNSym^{\circledast}\ZNSym^{\circledast}\in \calC$, so by maximality,
\[\ZNSym^{\circledast}\ZNSym^{\circledast}\subseteq \ZNSym^{\circledast},\]
and $\ZNSym^{\circledast}$ is a subalgebra of $\ZNSym^*$. 

\textit{Third step}. Let us prove that if $\lambda \in \ZNSym^\bigcirc \cap \ZNSym^*_n$, then $\delta(\lambda)\in  \ZNSym^*_n\otimes  \ZNSym^*_n$. Let $a$, $b\in \ZNSym$, homogeneous of respective degrees $k$ and $l$.
\begin{align*}
\theta_{\ZNSym,\ZNSym}\circ \delta(\lambda)(x\otimes y)&=\lambda(x\diamond y).
\end{align*}
If $k\neq l$, then $x\diamond y=0$ by Lemma \ref{lemmediamond}.
If $k=l\neq n$, then $x\diamond y\in \ZNSym_k$ and, as $\lambda\in \ZNSym_n$, $\lambda(x\diamond y)$. Consequently, 
\begin{align*}
\theta_{\ZNSym,\ZNSym}\circ \delta(\lambda)&\in \left(\sum_{(k,l)\neq (n,n)} \ZNSym_k\otimes \ZNSym_n\right)^\perp\cap \im(\theta_{\ZNSym,\ZNSym})\\
&=\theta_{\ZNSym,\ZNSym}(\ZNSym^*_n\otimes \ZNSym^*_n),
\end{align*}
so, as $\theta_{\ZNSym,\ZNSym}$ is injective, $\delta(\lambda)\in  \ZNSym^*_n\otimes  \ZNSym^*_n$.

\textit{Fourth step}. Let $C\in \calC$. We put
\[\gr(C)=\bigoplus_{n=0}^\infty \pi_n(C),\]
where $\pi_n:\ZNSym^{\star\gr}\longrightarrow \ZNSym^{\star\gr}_n$ is the canonical surjection. Let $\lambda\in C$ and $n\in \N$. By homogeneity of $\Delta$,
\begin{align*}
\Delta\circ \pi_n(\lambda)&=\sum_{k=0}^n (\pi_k\otimes \pi_{n-k})\circ \Delta(\lambda)\in \sum_{k=0}^n \pi_k(C)\otimes \pi_{n-k}(C)\subseteq \gr(C)\otimes \gr(C).
\end{align*}
As $\delta(\ZNSym^\bigcirc \cap \ZNSym^*_n)\subseteq \ZNSym^*_n\otimes \ZNSym^*_n$,
\begin{align*}
\delta\circ \pi_n(\lambda)&=(\pi_n\otimes \pi_n)\circ  \delta(\lambda)\in (\pi_n\otimes \pi_n)(C\otimes C)\subseteq \gr(C)\otimes \gr(C).
\end{align*}
Therefore, $\gr(C)\in \calC$. For $C=\ZNSym^{\circledast}$, we obtain by maximality that $\gr(\ZNSym^{\circledast})\subseteq \ZNSym^{\circledast}$, so $\ZNSym^{\circledast}$ is a graded subspace of $\ZNSym^{\star\gr}$. We finally obtain that $\ZNSym^{\circledast}$ is a graded subbialgebra of $(\ZNSym^{\star\gr},m,\Delta)$, stable under $\delta$, and that
\begin{align*}
&\forall n\in \N,&\delta(\ZNSym^{\circledast}_n)&\subseteq \ZNSym^{\circledast}_n\otimes \ZNSym^{\circledast}_n.
\end{align*}

\textit{Fifth step}. Let us now prove that $(\ZNSym^{\circledast},\delta)$ has a counit. Note that $(\ZNSym,\diamond)$ is not a unitary algebra. We consider the restriction of $\epsilon$ to $\ZNSym^{\circledast}$: 
\begin{align*}
&\lambda\in \ZNSym^{\circledast},&\epsilon(\lambda)&=\sum_{n=0}^\infty \lambda_{(n)}.
\end{align*}
This is well-defined, as we deal with elements of $\ZNSym^{\star\gr}$.
Let $\lambda \in \ZNSym^{\circledast}$. For any $x\in \ZNSym$,
\begin{align*}
(\epsilon\otimes \id)\circ \delta(\lambda)(x)&=\sum_{k=0}^\infty \theta_{\ZNSym,\ZNSym}\circ \delta(\lambda)(\sigma_k\otimes x)=\sum_{k=0}^\infty \lambda(\sigma_k\diamond x)=\sum_{k=0}^\infty \lambda(\pi_k(x))=\lambda(x).
\end{align*} 
We used Lemma \ref{lemmediamond}-2 for the third equality. Therefore, $(\epsilon\otimes \id)\circ \delta(\lambda)=\lambda$. Similarly, $(\id\otimes\epsilon)\circ \delta(\lambda)=\lambda$.
By restriction, $\epsilon$ is a character of $\ZNSym^\circledast$. We proved that $(\ZNSym,m,\delta)$ is a counitary subbialgebra of the (non counitary) bialgebra $(\ZNSym^\bigcirc,m,\delta)$. 

\textit{Last step}. It remains to prove that $\ZNSym^\circledast$ is a double bialgebra.
Let $\lambda\in \ZNSym^{\circledast}$. For any $x\in \ZNSym$,
\begin{align*}
(\varepsilon_\Delta\otimes \id)\circ \delta(\lambda)(x)&=\theta_{\ZNSym,\ZNSym}\circ \delta(\lambda)(1\otimes x)=\lambda (1\diamond x)=\varepsilon_\Delta(x)\lambda(1)=\varepsilon_\Delta(\lambda)\uuline{1}(x),
\end{align*}
so $(\varepsilon_\Delta\otimes \id)\circ \delta(\lambda)=\varepsilon_\Delta(\lambda)\uuline{1}$. Let $\lambda \in \ZNSym^{\circledast}$. For any $x$, $y$, $z\in \ZNSym$, by Lemma \ref{lemmadoubledual},
\begin{align*}
&\theta_{\ZNSym,\ZNSym,\ZNSym}\circ (\Delta \otimes \id)\circ \delta(\lambda)(x\otimes y\otimes z)\\
&=\theta_{\ZNSym,\ZNSym}\circ\delta(\lambda)(xy\otimes z)\\
&=\lambda((xy)\diamond z)\\
&=\sum \lambda\left(\left(x\diamond z^{(1)}\right)\left(y\diamond z^{(2)}\right)\right)\\
&=\sum \theta_{\ZNSym,\ZNSym}\circ \Delta(\lambda)\left(x\diamond z^{(1)}\otimes y\diamond z^{(2)}\right)\\
&=\sum  \theta_{\ZNSym,\ZNSym,\ZNSym,\ZNSym}\circ(\delta\otimes\delta)\circ \Delta(\lambda)\left(x\otimes z^{(1)}\otimes y\otimes z^{(2)}\right) \\
&=\theta_{\ZNSym,\ZNSym,\ZNSym}\circ m_{1,3,24}\circ (\delta\otimes\delta)\circ \Delta(\lambda)(x\otimes y\otimes z).
\end{align*}
Therefore, $\theta_{\ZNSym,\ZNSym,\ZNSym}\circ (\Delta \otimes \id)\circ \delta(\lambda)=\theta_{\ZNSym,\ZNSym,\ZNSym}\circ m_{1,3,24}\circ (\delta\otimes\delta)\circ \Delta$. As $\theta_{\ZNSym,\ZNSym,\ZNSym}$ is injective, 
$(\Delta \otimes \id)\circ \delta(\lambda)=m_{1,3,24}\circ (\delta\otimes\delta)\circ \Delta(\lambda)$.
\end{proof}

\begin{theo}\label{theo4.5}
As a vector space,
\[\ZNSym^{\circledast}=\bigoplus_{n=0}^\infty \bigoplus_{\alpha_0,\ldots,\alpha_n\in \U\cup\{0\}} \ZNSym^{\star\gr}_{\alpha_0,\ldots,\alpha_n}.\]
\end{theo}

\begin{proof}
Firstly, as $\ZNSym^\star_0=\K[X]^\star$, $\ZNSym^{\circledast}_0=\K[X]^\circledast$.

$\subseteq$. Let $\lambda\in \ZNSym^{\circledast}$. We write $\lambda$ as a linear span of nonzero terms $\lambda^0 k_0\cdots k_n\lambda^n$, with $\lambda^i\in \K[X]^\star_{\alpha_i}$ for any $i\in \{0,\ldots,n\}$.
As $\ZNSym^\circledast$ is a graded subcoalgebra (for $\Delta$), applying iterations of the coproduct and conserving components of degree $0$, we obtain that for any $i$, $\lambda^i\in \ZNSym^{\circledast}_0=\K[X]^\circledast$.
Consequently, $\alpha_i\in \U\cup\{0\}$ for any $i$.

$\supseteq$. Let $\lambda\in \displaystyle \bigoplus_{n=0}^\infty \bigoplus_{\alpha_0,\ldots,\alpha_n\in \U\cup\{0\}} \ZNSym^{\star\gr}_{\alpha_0,\ldots,\alpha_n}$.
Let $\omega,\omega'\in \Omega$. 
\begin{align*}
\diamond^*\circ \lambda(s_\omega\otimes s_{\omega'})&=\sum_{\substack{M\in \calM_{l,k}(\N),\\ (1\cdots 1)M=\omega,\\
(1\cdots 1)M^\top=\omega'}} \lambda(\sigma_M)=\sum_{\substack{M\in \calM_{l,k}(\N),\\ (1\cdots 1)M=\omega,\\
(1\cdots 1)M^\top=\omega'}} \Lambda^{\elim(\sigma_M)}_{Z(\sigma_M)}.
\end{align*}
Note that this is a finite sum. Moreover, $Z(\sigma_M)$ is a polynomial map $P_M$ in $(Z(\omega),Z(\omega'))$ (see Example \ref{exM} for more details).
As $\Lambda^{\elim(\sigma_M)}$ is a tensor of elements in $\K[X]^\circledast$, 
there exists an operator $\rho_M$, obtained by iterations of $\Delta$ and $\delta$ on $\K[X]^\circledast$, such that
\[ \Lambda^{\elim(\sigma_M)}_{Z(\sigma_M)}=\rho_M\circ \Lambda^{\elim(\sigma_M)}_{Z(\omega),Z(\omega')}.\]

Therefore, $\diamond^*\circ \lambda$ is the image by $\theta_{\ZNSym,\ZNSym}$ of a finite sum of tensors
of elements of $\displaystyle \bigoplus_{n=0}^\infty \bigoplus_{\alpha_0,\ldots,\alpha_n\in \U\cup\{0\}} \ZNSym^{\star\gr}_{\alpha_0,\ldots,\alpha_n}$.
We deduce that this subspace is a subcoalgebra of $\ZNSym^\bigcirc$.
As a conclusion, it is a graded double subcoalgebra included in $\ZNSym^{\star\gr}\cap \ZNSym^\bigcirc$,
so it is included in $\ZNSym^\circledast$ by maximality.
\end{proof}

\begin{example}\label{exM}
Let $a\in \N_{>0}$. Then 
\[P_{\begin{pmatrix}a\end{pmatrix}}(k_0,k_1,l_0,l_1)=(l_0(k_0+k_1+1)+k_0,k_1+l_1(k_0+k_1+1)),\]
corresponding to the listing of the zeros (columns after columns) of the matrix 
\[\begin{pmatrix}
0_{k_0,l_0}&0_{k_0,1}&0_{k_0,l_1}\\
0_{1,l_0}&a&0_{1,l_1}\\
0_{k_1,l_0}&0_{k_1,1}&0_{k_1,l_1}
\end{pmatrix}.\]
Let $a$,$ b$, $c$, $d\in \N_{>0}$. Then 
\begin{align*}
P_{\begin{pmatrix}a&b\\c&d\end{pmatrix}}(k_0,k_1,k_2,l_0,l_1,l_2)&=\begin{pmatrix}
l_0(k_0+k_1+k_2+2)+k_0,\\k_1,\\k_2+l_1(k_0+k_1+k_2+2)+k_0,\\k_1,\\k_2+l_2(k_0+k_1+k_2+2)
\end{pmatrix}
\end{align*}
corresponding to the listing of the zeros (columns after columns) of the matrix 
\[\begin{pmatrix}
0_{k_0,l_0}&0_{k_0,1}&0_{k_0,l_1}&0_{k_0,1}&0_{k_0,l_2}\\
0_{1,l_0}&a&0_{1,l_1}&b&0_{1,l_2}\\
0_{k_1,l_0}&0_{k_1,1}&0_{k_1,l_1}&0_{k_1,1}&0_{k_1,l_2}\\
0_{1,l_0}&c&0_{1,l_1}&d&0_{1,l_2}\\
0_{k_2,l_0}&0_{k_2,1}&0_{k_2,l_1}&0_{k_2,1}&0_{k_2,l_2}
\end{pmatrix}.\]
Let $a$,$ b$, $c\in \N_{>0}$. Then 
\begin{align*}
P_{\begin{pmatrix}a&b\\c&0\end{pmatrix}}(k_0,k_1,k_2,l_0,l_1,l_2)&=\begin{pmatrix}
l_0(k_0+k_1+k_2+2)+k_0,\\k_1,\\k_2+l_1(k_0+k_1+k_2+2)+k_0,\\k_1+1+k_2+l_2(k_0+k_1+k_2+2)
\end{pmatrix}
\end{align*}
corresponding to the listing of the zeros (columns after columns) of the matrix 
\[\begin{pmatrix}
0_{k_0,l_0}&0_{k_0,1}&0_{k_0,l_1}&0_{k_0,1}&0_{k_0,l_2}\\
0_{1,l_0}&a&0_{1,l_1}&b&0_{1,l_2}\\
0_{k_1,l_0}&0_{k_1,1}&0_{k_1,l_1}&0_{k_1,1}&0_{k_1,l_2}\\
0_{1,l_0}&c&0_{1,l_1}&0&0_{1,l_2}\\
0_{k_2,l_0}&0_{k_2,1}&0_{k_2,l_1}&0_{k_2,1}&0_{k_2,l_2}
\end{pmatrix}.\]
\end{example}

\begin{theo}\label{theomorphismedouble}
Let $(B,m,\Delta,\delta)$ be a double bialgebra, such that $(B,m,\Delta)$ is graded, with
\begin{align*}
&\forall n\in \N,&\delta(B_n)&\subseteq B_n\otimes B.
\end{align*}
The unique homogeneous morphism of double bialgebras from $B$ to $\ZNSym^\circledast$ is the morphism $\Phi_{\epsilon_\delta}$ associated to the counit $\epsilon_\delta$ of the coproduct $\delta$ in Theorem \ref{theoterminalNSym}.
\end{theo}

\begin{proof}
\textit{Unicity}. Such a morphism $\Psi$ should satisfy $\epsilon_\delta\circ \Psi=\epsilon\circ \Psi=\epsilon$. The unicity in Theorem \ref{theoterminalNSym} implies that $\Psi=\Phi_{\epsilon_\delta}$.

\textit{Existence}. Let us prove that for any $n\geq 0$, for any $b\in B_n$, for any $\omega,\omega'\in\Omega$,
\[\diamond^*\circ \Phi_{\epsilon_\delta}(b)(\sigma_{\omega}\otimes \sigma_{\omega'})=\theta_{\ZNSym,\ZNSym}\circ (\Phi_{\epsilon_\delta}\otimes \Phi_{\epsilon_\delta})\circ \delta(b)(\sigma_{\omega}\otimes \sigma_{\omega'}).\]
We proceed by induction on $\ell(\omega)$. If $\ell(\omega)=0$, then $s_\omega=1$. 
\begin{align*}
\diamond^*\circ \Phi_{\epsilon_\delta}(b)(1\otimes \sigma_{\omega'})&=\Phi_{\epsilon_\delta}(b)(\varepsilon_\Delta(\sigma_{\omega'}))=\varepsilon_\Delta(\sigma_{\omega'})\Phi_{\epsilon_\delta}(b)(1)
=\varepsilon_\Delta(\sigma_{\omega'})\varepsilon_\Delta\circ \Phi_{\epsilon_\delta}(b)=\varepsilon_\Delta(\sigma_{\omega'})\varepsilon_\Delta(b),
\end{align*}
whereas
\begin{align*}
(\Phi_{\epsilon_\delta}\otimes \Phi_{\epsilon_\delta})\circ \delta(b)1\otimes \sigma_{\omega'})&=(\varepsilon_\Delta\circ \Phi_{\epsilon_\delta}\otimes \Phi_{\epsilon_\delta})\circ \delta(b)(\sigma_{\omega'})\\
&=(\varepsilon_\Delta\otimes \Phi_{\epsilon_\delta})\circ \delta(b)(\sigma_{\omega'})\\
&=\varepsilon_\Delta(b)\Phi_{\epsilon_\delta}(1_B)(\sigma_{\omega'})\\
&=\varepsilon_\Delta(b)\underline{1}(\sigma_{\omega})\\
&=\varepsilon_\Delta(b)\varepsilon_\Delta(\sigma_{\omega'}).
\end{align*}
If $\ell(\omega)=1$, then $\omega=(n)$, for $n\geq 0$. We can assume that $b$ is homogeneous. Its degree is denoted by $m$.
\begin{align*}
\theta_{\ZNSym,\ZNSym}\circ\diamond^*\circ\Phi_{\epsilon_\delta}(b)(\sigma_n\otimes \sigma_{\omega'})&=\Phi_{\epsilon_\delta}(b)(\pi_n(\sigma_{\omega'})
=\begin{cases}
\Phi_{\epsilon_\delta}(b)(\sigma_{\omega'})\mbox{ if }m=n=\wt(\omega'),\\
0\mbox{ otherwise}.
\end{cases}
\end{align*}
On the other hand,
\begin{align*}
\theta_{\ZNSym,\ZNSym}\circ(\Phi_{\epsilon_\delta}\otimes \Phi_{\epsilon_\delta})\circ \delta(b)(\sigma_{(n)}\otimes \sigma_{\omega'})&=\begin{cases}
(\epsilon\circ \Phi_{\epsilon_\delta}\otimes \Phi_{\epsilon_\delta})\circ \delta(b)(\sigma_{\omega'})\mbox{ if }m=n,\\
0\mbox{ otherwise}
\end{cases}\\
&=\begin{cases}
(\epsilon_\delta \otimes \Phi_{\epsilon_\delta})\circ \delta(b)(\sigma_{\omega'})\mbox{ if }m=n,\\
0\mbox{ otherwise}
\end{cases}\\
&=\begin{cases}
(\Phi_{\epsilon_\delta}(b)(\sigma_{\omega'})\mbox{ if }m=n,\\
0\mbox{ otherwise}
\end{cases}\\
&=\begin{cases}
\Phi_{\epsilon_\delta}(b)(\sigma_{\omega'})\mbox{ if }m=n=\wt(\omega'),\\
0\mbox{ otherwise}.
\end{cases}
\end{align*}
We use the fact that $\delta(b)\in B_m\otimes B$, so $(\Phi_{\epsilon_\delta}\otimes \Phi_{\epsilon_\delta})\circ \delta(b)\in \ZNSym^\circledast_m\otimes \ZNSym^\circledast$, for the first equality.

Let us assume the result at all rank $<n$, with $n\geq 2$. We put $\omega=\omega_1\omega_2$, with $\ell(\omega_1)=1$ and $\ell(\omega_2)=n-1$. Then, putting $y=s_{\omega'}$,
\begin{align*}
\diamond^*\circ\Phi_{\epsilon_\delta}(b)(s_\omega,y)
&=\sum_y\Phi_{\epsilon_\delta}(b)\left(\left(s_{\omega_1}\diamond y^{(1)}\right)\left(s_{\omega_2}\diamond y^{(2)}\right)\right)\\
&=\sum_y \Delta\circ \Phi_{\epsilon_\delta}(b)\left(\left(s_{\omega_1}\diamond y^{(1)}\right)\otimes \left(s_{\omega_2}\diamond y^{(2)}\right)\right)\\
&=\sum_y \theta_{\ZNSym,\ZNSym}\circ(\Phi_{\epsilon_\delta}\otimes \Phi_{\epsilon_\delta})\circ \Delta(b)\left(s_{\omega_1}\diamond y^{(1)}\otimes s_{\omega_2}\diamond y^{(2)}\right)\\
&=\sum_y \theta_{\ZNSym^4}\circ(\Phi_{\epsilon_\delta}\otimes \Phi_{\epsilon_\delta}\otimes \Phi_{\epsilon_\delta}\otimes \Phi_{\epsilon_\delta})\circ (\delta\otimes \delta)\circ \Delta(b)\left(s_{\omega_1}\otimes y^{(1)}\otimes s_{\omega_2}\otimes y^{(2)}\right)\\
&=\theta_{\ZNSym^3}\circ m_{1,3,24}\circ (\Phi_{\epsilon_\delta}\otimes \Phi_{\epsilon_\delta}\otimes \Phi_{\epsilon_\delta}\otimes \Phi_{\epsilon_\delta})\circ (\delta\otimes \delta)\circ \Delta(b)(s_{\omega_1}\otimes s_{\omega_2}\otimes y)\\
&=\theta_{\ZNSym^3}\circ(\Phi_{\epsilon_\delta}\otimes\Phi_{\epsilon_\delta}\otimes \Phi_{\epsilon_\delta})\circ m_{1,3,24}\circ(\delta\otimes \delta)\circ \Delta(b)(s_{\omega_1}\otimes s_{\omega_2}\otimes y)\\
&=\theta_{\ZNSym^3}\circ(\Phi_{\epsilon_\delta}\otimes\Phi_{\epsilon_\delta}\otimes \Phi_{\epsilon_\delta})\circ(\Delta\otimes \id)\circ \delta(b)(s_{\omega_1}\otimes s_{\omega_2}\otimes y)\\
&=\theta_{\ZNSym^3}\circ(\Delta\otimes \id)\circ (\Phi_{\epsilon_\delta}\otimes \Phi_{\epsilon_\delta})\circ \delta(b)(s_{\omega_1}\otimes s_{\omega_2}\otimes y)\\
&=\theta_{\ZNSym,\ZNSym}\circ (\Phi_{\epsilon_\delta}\otimes \Phi_{\epsilon_\delta})\circ \delta(b)(s_\omega\otimes y).
\end{align*}
So $\diamond^*\circ \Phi_{\epsilon_\delta}=\theta_{\ZNSym,\ZNSym}\circ(\Phi_{\epsilon_\delta}\otimes \Phi_{\epsilon_\delta})\circ \delta$. As a consequence, 
$\diamond^*(B)\subseteq \theta_{\ZNSym,\ZNSym}(B\otimes B)$. This implies that $B\subseteq \ZNSym^\bigcirc$.
Moreover, $\Phi_{\epsilon_\delta}$ is a coalgebra morphism from $(B,\delta)$ to $(\ZNSym^\bigcirc,\delta)$.

As $\Phi_{\epsilon_\delta}$ is also a coalgebra morphism from $B$ to $(\ZNSym^{\star\gr},\Delta)$, $\Phi_{\epsilon_\delta}(B)$ is a included in $\ZNSym^{\star\gr}\cap\ZNSym^\bigcirc$, and is stable under both $\Delta$ and $\delta$, so it is included in $\ZNSym^\circledast$.
As a conclusion, $\Phi_{\epsilon_\delta}$ is a homogeneous double bialgebra morphism from $B$ to $\ZNSym^\circledast$. 
\end{proof}

As for any $n\in \N$, $\delta(\QSym_n)\subseteq \QSym_n\otimes\QSym_n$:

\begin{cor}\label{cor4.7}
The morphism $\Phi_{\epsilon_\delta}$ induces a double bialgebra isomorphism from $\QSym$ to $\QSym'$.
The morphism $\phi_\epsilon$ induces a surjective double bialgebra morphism from $\ZNSym^{\circledast}$ to $\K[X]^\circledast$. 
\end{cor}

\section{An example based on graphs}

\subsection{Reminders}

We here recall the construction of the second coproduct of \cite{Foissy36}, used in \cite{Foissy58}. We refer to \cite{Harary1969} for the classical notions on graphs.
For us, a graph means a finite graph, with simple edges and no loop. If $G$ is a graph, its set of vertices is denoted by $V(G)$, and its set of edges by $E(G)$. We denote by $\cc(G)$ the number of its connected components and by $v(G)$ the number of its vertices.

Let $G$ and $H$ be two graphs, such that $V(G)\cap V(H)=\emptyset$. The graph $G\sqcup H$ is defined by
\begin{align*}
V(G\sqcup H)&=V(G)\sqcup V(H),&E(G\sqcup H)&=E(G)\sqcup E(H).
\end{align*}
Let $G$ be a graph, and let $Y\subseteq V(G)$. We define the graph $G_{\mid Y}$ by
\begin{align*}
V(G_{\mid Y})&=Y,&E(G_{\mid Y})&=\{e\in E(G)\mid e\subseteq Y\}.
\end{align*}
Let $G$ be a graph and $\sim$ be an equivalence on $V(G)$. We define the graphs $G\mid \sim$ and $G/{\sim}$ by
\begin{align*}
V(G\mid\sim)&=V(G),&E(G\mid\sim)&=\{\{x,y\}\in E(G)\mid x\sim y\},\\
V(G/{\sim})&=V(G)/{\sim},&E(G/{\sim})&=\{\pi_\sim(\{x,y\})\mid \{x,y\}\in E(G),\:x \sim \hspace{-3.5mm} / \hspace{2mm} y \}.
\end{align*}
We shall say that $\sim\in \calE[G]$ if for any $Y\in X/{\sim}$, $G_{\mid Y}$ is connected.

We define a bialgebra $\calB_\calG$ of graphs as follows.
\begin{itemize}
\item As a vector space, $\calB_\calG$ is generated by the set of graphs\footnote{More accurately, the set of isomorphism classes of graphs.}.
\item Let $G$ and $H$ be two graphs. Then $GH$ is equal to $G\sqcup H$.
\item Let $G$ be a graph. Then 
\[\delta(G)=\sum_{\sim\in \calE[G]} G/{\sim}\otimes G\mid \sim.\]
The counit is given by
\[\epsilon(G)=\begin{cases}
1\mbox{ if }E(G)=\emptyset,\\
0\mbox{ otherwise}.
\end{cases}\]
\end{itemize}
For example,
\begin{align*}
\delta(\tun)&=\tun\otimes \tun,&
\delta(\ttroisun)&=\ttroisun\otimes \tun\tun\tun+2\tdeux\otimes\tdeux\tun+\tun\otimes\ttroisun,\\
\delta(\tdeux)&=\tdeux\otimes \tun\tun+\tun\otimes \tdeux,&
\delta(\grtroisun)&=\grtroisun\otimes \tun\tun\tun+3\tdeux\otimes\tdeux\tun+\tun\otimes\grtroisun.
\end{align*}

Let $G$ and $H$ be two graphs. Then
\begin{align*}
v(GH)&=v(G)+v(H),&\cc(GH)&=\cc(G)+\cc(H).
\end{align*}
Let $G$ be a graph and $\sim\in \calE[G]$. Then
\begin{align*}
v(G/{\sim})&=\cl(\sim),&\cc(G/{\sim})&=\cc(G),\\
v(G\mid\sim)&=v(G),&\cc(G\mid\sim)&=\cl(\sim),
\end{align*}
where $\cl(\sim)$ is the number of classes of $\sim$. As a consequence, we put, for any graph $G$,
\[\deg(G)=v(G)-\cc(G).\]
This defines a graduation of $\calH_\calB$. The component of degree $0$ has for basis the set of graphs with no edge, so is the subalgebra of $\calH_\calB$ generated by $\grun$.

\subsection{Bergman colorations of edges}

The following definitions were introduced in \cite{Foissy58}:

\begin{defi}\label{defibergman}
Let $G$ be a graph and $n\geq 1$. 
\begin{enumerate}
\item An $n$-coloration of $G$ is a map $c:E(G)\longrightarrow [n]$.
\item Let $c:E(G)\longrightarrow [n]$ be an $n$-coloration of $G$. We shall say that it is Bergman if for any cycle $C$ of $G$, the minimal value of $c$ obtained on $C$ is obtained at least twice on $C$. 
The set of Bergman $n$-colorations of $G$ is denoted by $B(G,n)$. The set of surjective Bergman $n$-colorations of $G$ is denoted by $SB(G,n)$. The set of surjective Bergman colorations of $G$ is denoted by $SB(G)$.
\item Let $c:E(G)\longrightarrow [n]$ be an $n$-coloration of $G$. For $i\in [n+1]$, we denote by $G_c^{(i)}$ the graph obtained from $G$ as follows:
\begin{enumerate}
\item Delete all the edges $e$ such that $c(e)<i$.
\item Contract all the edges $e$ such that $c(e)>i$.
\item Eliminate the superfluous multiple edges which may have appeared during the second step.
\end{enumerate}
In particular, $G_c^{(n+1)}=\grun^{v(G)}$.
\end{enumerate}\end{defi}

We proved in \cite{Foissy58} that for any graph $G$, for any $n\geq 1$,
\begin{align}
\label{eqdelta} \delta^{(n-1)}(G)&=\sum_{c\in B(G,n)} G_c^{(1)}\otimes\cdots\otimes G_c^{(n)}.
\end{align}
Let $G$ be a graph and $c$ be a Bergman $n$-coloration of $G$. We fix $i\in [n]$. As the contraction of any edge of a graph decreases the number of vertices by $1$, for any $i\in [n]$,
\[v\left(G_c^{(i)}\right)=v(G)-|c^{-1}(\{i+1,\ldots,n\})|=|c^{-1}([i])|.\]
The construction of the coproduct implies that for any $i\in [n]$,
\[\cc\left(G_c^{(i)}\right)=v\left(G_c^{(i-1)}\right),\] 
which gives
\[\deg\left(G_c^{(i)}\right)=|c^{-1}([i])|-|c^{-1}([i-1])|=|c^{-1}(i)|.\]
In particular, if $c^{-1}(i)=\emptyset$, then $\deg\left(G_c^{(i)}\right)=0$.
Finally, observing that $G_c^{(n+1)}=\grun^{v(G)}$, 
\begin{align*}
v\left(G_c^{(n+1)}\right)&=\cc\left(G_c^{(n+1)}\right)=v(G),&\deg\left(G_c^{(n+1)}\right)&=0.
\end{align*}

\begin{prop}
Let $\lambda$ be a character of $\calH_\calB$. We put $\alpha=\lambda(\grun)$. Then, for any graph $G$,
\[\Phi_\lambda(G)=\sum_{c\in SB(G)} \lambda\left(G_c^{(1)}\cdots G_c^{\max(c)}\right)\underline{\alpha^{\cc\left(G_c^{(1)}\right)}} \deg\left(G_c^{(1)}\right)\cdots \underline{\alpha^{\cc\left(G_c^{(r)}\right)}}
\deg\left(G_c^{(r)}\right)\underline{\alpha^{\cc\left(G_c^{(r+1)}\right)}}.\]
\end{prop}

\begin{proof}
Let $\omega\in \N^n$. As any Bergman $n$-coloration $c'$ can be uniquely decomposed as the composition of a surjective Bergman decoration $c$ and an increasing injection of $[\max(c)]$ into $[n]$, (\ref{eqdelta}) can be rewritten as
\begin{align}
\label{eqdelta2} \delta^{(n-1)}(G)&=\sum_{r=1}^n \sum_{c\in SB(G,r)} \sum_{1\leq i_1<\cdots<i_r\leq n} \left(\grun^{\cc\left(G_c^{(1)}\right)}\right)^{\otimes (i_1-1)}\otimes G_c^{(1)}\otimes \left(\grun^{\cc\left(G_c^{(2)}\right)}\right)^{\otimes (i_2-i_1-1)}\\
\nonumber&\hspace{1cm}\otimes G_c^{(2)}\otimes \cdots\otimes G_c^{(r)}\otimes \left(\grun^{\cc\left(G_c^{(r+1)}\right)}\right)^{\otimes (n-i_r)}.
\end{align}
We put $\elim(\omega)=\omega_1\cdots\omega_r$. Then, by (\ref{eqdelta2}),
\begin{align*}
\Phi_\lambda(G)_\omega&=\lambda^{\otimes n}\circ \left(\pi_0^{\otimes Z_0(\omega)} \otimes \pi_{\omega_1}\otimes\cdots \otimes \pi_{\omega_r}\otimes \pi_0^{\otimes Z_r(\omega)}\right)\circ \delta^{(n-1)}(G)\\
&=\sum_{r=1}^n \sum_{\substack{c\in SB(G,r),\\ \forall i\in [r], \:\deg\left(G_c^{(i)}\right)=\omega_i}}\alpha^{\cc\left(G_c^{(1)}\right)Z_0(\omega)}\lambda\left(G_c^{(1)}\right)\cdots \lambda\left(G_c^{(r)}\right)\alpha^{\cc\left(G_c^{(r+1)}\right)Z_r(\omega)}\\
&=\sum_{r=1}^n \sum_{\substack{c\in SB(G,r),\\ \forall i\in [r], \:\deg\left(G_c^{(i)}\right)=\omega_i}}\lambda\left(G_c^{(1)}\cdots G_c^{(r)}\right)\alpha^{\cc\left(G_c^{(1)}\right)Z_0(\omega)}\cdots \alpha^{\cc\left(G_c^{(r+1)}\right)Z_r(\omega)}\\
&=\left(\sum_{c\in SB(G)} \lambda\left(G_c^{(1)}\cdots G_c^{\max(c)}\right)\underline{\alpha^{\cc\left(G_c^{(1)}\right)}} \deg\left(G_c^{(1)}\right)\cdots \underline{\alpha^{\cc\left(G_c^{(r)}\right)}}
\deg\left(G_c^{(r)}\right)\underline{\alpha^{\cc\left(G_c^{(r+1)}\right)}}\right)_\omega,
\end{align*}
which gives the result.
\end{proof}

\begin{remark}
In particular, if $\lambda(\grun)=1$, then $\Phi_\lambda(\calH_\calB)\subseteq \QSym'$, and for any graph $G$,
\[\Phi_\lambda(G)=\Phi_\epsilon\left(\sum_{c\in SB(G)}  \lambda\left(G_c^{(1)}\cdots G_c^{\max(c)}\right)\left(\deg\left(G_c^{(1)}\right),\ldots,\deg\left(G_c^{\max(c)}\right)\right)\right).\]
\end{remark}

\bibliographystyle{amsplain}
\bibliography{biblio}

\end{document}